\documentclass[a4paper,11pt]{article}
\usepackage[margin=27mm,top=25mm,bottom=26mm,headheight=14pt,headsep=7mm,footskip=12mm]{geometry}
\usepackage[T1]{fontenc}
\usepackage{lmodern,microtype}
\usepackage{amsmath,amssymb,amsthm,fancyhdr,needspace}
\usepackage[unicode,hidelinks,bookmarksnumbered=true,bookmarksdepth=2]{hyperref}
\newcommand*{\paperauthor}{Bing He, Junfei Cao}
\hypersetup{pdfauthor={\paperauthor},pdftitle={Strong stable and unstable manifolds of deep-water Stokes waves},
pdfsubject={Berti's Problem P3,4 for pure gravity waves},
pdfkeywords={Stokes waves, gravity water waves, strong stable and unstable manifolds, Benjamin-Feir instability, Bloch spectrum, analytic parameterization}}
\newtheorem{basicthm}{Theorem}

\newtheorem{mainthm}{Theorem}

\newtheorem{thm}{Theorem}[section]
\newtheorem{lem}[thm]{Lemma}
\newtheorem{prop}[thm]{Proposition}
\newtheorem{cor}[thm]{Corollary}
\theoremstyle{remark}
\newtheorem{remark}[thm]{Remark}
\newtheorem*{plainremark}{Remark}
\numberwithin{equation}{section}
\newcommand{\step}[1]{\par\smallskip\noindent\textbf{#1}\enspace}
\newcommand{\sref}[1]{Section~\ref{#1}}
\newcommand{\doi}[1]{\href{https://doi.org/#1}{\nolinkurl{#1}}}
\newcommand{\arX}[1]{\href{https://arxiv.org/abs/#1}{\mbox{arXiv\:#1}}}
\newcommand{\mathscrB}{\mathcal B}
\newcommand{\TT}{\mathbb T_N}
\newcommand{\dd}{\partial}
\newcommand{\eps}{\varepsilon}
\newcommand{\re}{\operatorname{Re}}
\newcommand{\im}{\operatorname{Im}}
\newcommand{\NN}{\mathcal N}
\newcommand{\HH}{\mathcal H}
\newcommand{\EE}{\mathcal E}
\newcommand{\FF}{\mathcal F}
\newcommand{\RR}{\mathcal R}
\newcommand{\av}[1]{\langle #1\rangle}
\newcommand{\ip}[2]{\langle #1,#2\rangle}
\def\B{\mathcal B}
\newcommand{\XX}{\mathcal X}
\newcommand{\cD}{\mathcal D}
\newcommand{\cT}{\mathcal T}
\newcommand{\R}{\mathbb R}

\newcommand{\Sq}{S_Q}
\newcommand{\wt}{\widetilde}
\newcommand{\id}{\mathrm{Id}}

\title{\bfseries Strong stable and unstable manifolds\\[4pt]of deep-water Stokes waves}
\author{Bing He and Junfei Cao\thanks{Corresponding author. E-mail: \href{mailto:jfcaomath@163.com}{\nolinkurl{jfcaomath@163.com}}.}\\[5pt]
\small School of Mathematics, Guangdong University of Education,\\
\small Guangzhou 510303, China}
\date{}

\begin{document}
\pdfbookmark[0]{Strong stable and unstable manifolds of deep-water Stokes waves}{front}
\maketitle
\begin{abstract}
We construct local real-analytic strong stable and unstable manifolds of small-amplitude Stokes waves in two-dimensional irrotational flow of infinite depth under gravity alone. With the phase fixed, this answers Berti's Problem $P_{3,4}$ in the local strong sense on every sufficiently long subharmonic torus. On the line and on tori, we characterize the manifolds at any threshold $\theta>0$ by the small classical half-orbits that converge at every exponential rate $0<r<\theta$. The threshold may lie inside a Bloch band. A resolvent estimate recovers the derivative lost in the invariance equation, and a time-dependent energy controls deviations from the graph. For wave amplitude $\eps$, every Bloch eigenvalue $\lambda$ outside the four-eigenvalue modulational cluster satisfies $|\re\lambda|\le C\eps^3$ uniformly in the collision index. At $\theta=3\eps^2/10$ each manifold has real dimension two on a suitable torus and infinite dimension for localized perturbations on the line. In both cases the dynamics are analytically linearizable.
\end{abstract}
{\small\noindent\textit{Keywords.} Stokes waves, gravity water waves, strong stable and unstable manifolds, Benjamin--Feir instability, Bloch spectrum, analytic parameterization.\par}
{\small\noindent\textit{Funding.} This work was supported by the National Natural Science Foundation of China (Grant No.~12471176).\par}

\section{Stokes waves and their asymptotic motions}\label{sec:intro}

\subsection{Berti's question}

Nguyen and Strauss \cite{NS} proved the modulational instability of small deep-water Stokes waves, and Berti, Maspero and Ventura \cite{BMV} described the unstable spectrum near zero. Chen and Su \cite{ChenSu} constructed solutions that start arbitrarily close to a Stokes wave and depart from the family of waves with varying amplitude and phase. In his ICM survey Berti \cite[p.~228, \S 3.4]{Berti} asks
\begin{quote}
\textbf{Problem $P_{3,4}$.} \emph{Is it possible to construct stable and unstable manifolds at the Stokes waves?}
\end{quote}

For small pure-gravity waves on sufficiently long subharmonic tori, Theorem~\ref{ma:basic} answers this question in the local strong sense. We fix the phase and use the full generalized eigenspaces of maximal growth. Each point of the local unstable manifold gives a classical solution that lifts to the Euler equations and converges to the prescribed wave as $t\to-\infty$. Reversibility gives the stable manifold. On the line, localized perturbations involve wave packets whose growth rates can approach a prescribed threshold from either side. Which solutions converge to the wave at every rate below that threshold? Theorem~\ref{ma:all} answers this question on both domains.

\subsection{The wave, the phase and the rate}\label{sec:phase}

We consider a two-dimensional incompressible irrotational fluid of infinite depth with unit gravity and zero surface tension. Let $\eps>0$ be the amplitude parameter of the $2\pi$-periodic Stokes branch in \cite[Theorem 2.1 and (2.8)]{BMV}. In the coordinate $x=X_{\rm lab}-ct$, where $X_{\rm lab}$ is horizontal position and $c=c_\eps$ is the wave speed, write $U_*=(\eta_*,\psi_*)$ for the stationary wave. Fix its phase so that the surface elevation $\eta_*$ is even and the surface trace $\psi_*$ of the velocity potential is odd. Then
\[
\eta_*=\eps\cos x+\tfrac12\eps^2\cos(2x)+O(\eps^3),\ \psi_*=\eps\sin x+\tfrac12\eps^2\sin(2x)+O(\eps^3),\ c=1+\tfrac12\eps^2+O(\eps^3).
\]
The expansions hold in every fixed Sobolev norm. We choose the Bernoulli gauge in which this wave is stationary. For an integer $N\ge1$ put
\[
 M=\R\ \text{or}\ M=\TT=\R/(2\pi N\mathbb Z),\ X^j=H^j(M;\R)^2,\ s\in\mathbb N,\ s\ge12 .
\]
Here $j\in\R$ is the Sobolev order. We use the same notation for complexifications, with $L^2$ inner product linear in the first argument. Write $U=(\eta,\psi)=U_*+w$, where $\eta$ is the elevation and $\psi$ the potential trace. On the line, localization means $w\in X^s$ even though $U_*$ is periodic. Write $\langle\xi\rangle=(1+\xi^2)^{1/2}$, use a hat for Fourier coefficients or transforms and $\|\cdot\|_2$ for the $L^2$ norm. The notation $a\lesssim b$ allows a fixed multiplicative constant, and $a\asymp b$ means both inequalities hold.

Let $G(\eta)\psi$ denote the outward normal flux multiplied by $\sqrt{1+\eta_x^2}$, defined by relative energy in \sref{sec:flux}. In the surface formulation of Zakharov \cite{Zakharov} and Craig and Sulem \cite{CraigSulem}, the equations read
\begin{equation}\label{eq:water}
 \dot U=\FF(U)=
 \begin{pmatrix}
 c\eta_x+G(\eta)\psi\\[2pt]
 c\psi_x-\eta-\frac12\psi_x^2+
 \dfrac{(G(\eta)\psi+\eta_x\psi_x)^2}{2(1+\eta_x^2)}
 \end{pmatrix}.
\end{equation}
Put $F(w)=\FF(U_*+w)=Lw+\NN(w)$ with $F(0)=0$ and $L=DF(0)$, where $DF$ denotes the Fr\'echet derivative. Thus $\NN$ is the nonlinear remainder. On a time interval $I$ we call $w$ a classical solution if
\[
 w\in C(I;X^s)\cap C^1(I;X^{s-1}),\ w_t=F(w)
\]
with the flux specified above. The reverser $\RR(\eta,\psi)(x)=(\eta(-x),-\psi(-x))$ satisfies $\RR U_*=U_*$ and $F(\RR w)=-\RR F(w)$.

A half-orbit is a solution on $I=(-\infty,0]$ on the unstable side or $I=[0,\infty)$ on the stable side. The term \emph{strong} refers to exponential convergence to $U_*$. For a given threshold $\theta>0$ we require
\begin{equation}\label{eq:rate}
 \forall\,0<r<\theta,\ \sup_{t\in I}e^{r|t|}\|w(t)\|_{X^s}<\infty .
\end{equation}
The bound may depend on $r$ and on the orbit. We call a graph \emph{locally invariant} if through each of its points sufficiently near $U_*$ there exists a classical solution on an open time interval about zero, and every such solution stays on the graph for as long as it remains in the chart. The existence requirement concerns initial data on the graph alone. We choose a smaller patch whose half-orbits remain in the chart in the direction of convergence. Two graphs have the same germ if they coincide in some neighborhood of $U_*$.

\subsection{Main results}

We fix the limiting phase. Translation is neutral on a torus, whereas on the line a small nonzero phase shift gives a periodic difference outside $X^s$. We construct solutions on the manifolds without assuming a flow on all of $X^s$.

We take $L$ on $X^0$ with domain $X^1$ when discussing its spectrum. Write $\sigma(T)$ and $\cD(T)$ for the spectrum and domain of an operator $T$, and $I$ for the identity in operator formulas. Decompose each spatial frequency as $k+\mu$, where $k\in\mathbb Z$ and the Floquet exponent $\mu$ belongs to $\mathfrak I=[-1/2,1/2)$. On $\TT$ one has $\mu N\in\mathbb Z$. The Bloch fiber $L_\mu$ of $L$ acts on $L^2(\mathbb T_1;\mathbb C^2)$ with domain $H^1(\mathbb T_1;\mathbb C^2)$. On periodic representatives $L_\mu f=e^{-i\mu x}L(e^{i\mu x}f)$, with $L$ acting on the quasiperiodic extension. This amounts to the Fourier shift $k\mapsto k+\mu$ in the linearized equation, as made precise in \eqref{eq:fib}. The positive Benjamin--Feir band is the interval $0<\mu<\underline\mu(\eps)$ where one of the two modulational eigenvalues near zero has positive real part. Its endpoint satisfies $\underline\mu(\eps)=2\sqrt2\,\eps(1+O(\eps))$ by \cite[Theorem 1.1]{BMV}.

On a torus meeting this band, write $\gamma=\max_{\lambda\in\sigma(L)}\re\lambda$ for its maximal growth rate. The fastest growing space is the sum of the full generalized eigenspaces at $\re\lambda=\gamma$. Reversibility gives the corresponding space at $-\gamma$.
\Needspace{10\baselineskip}
\begin{basicthm}\label{ma:basic}
Fix an integer $s\ge12$. For every sufficiently small $\eps>0$ and every integer $N$ with $1/N$ in the open Benjamin--Feir band, there are nontrivial real-analytic local strong stable and unstable manifolds through $U_*$ on $\TT$. They are tangent to the real spaces of fastest decay and growth, respectively, and have the same finite dimension. Their dynamics are analytically conjugate to the corresponding linear restrictions. Through each point of either manifold sufficiently close to $U_*$ there is a unique small classical solution on the corresponding half-line. It converges exponentially to $U_*$ and lifts to a solution of the free-boundary Euler equations.
\end{basicthm}

For fixed $\eps$ every sufficiently large $N$ qualifies. Section~\ref{sec:basic} proves that $\gamma$ is attained. At degree $k\ge2$ the resolvent parameters have real part $k\gamma>\gamma$, so this construction is independent of Theorems~\ref{ma:all} and~\ref{ma:peak}.

\begin{mainthm}\label{ma:answer}
Fix $s\ge12$. For each sufficiently small $\eps>0$ set
\[
 \theta_\eps=\tfrac3{10}\eps^2,\ N_\eps=\left\lfloor(2\eps)^{-1}+\tfrac12\right\rfloor .
\]
In $U_*+X^s$ equation \eqref{eq:water} admits nontrivial real-analytic embedded local strong stable and unstable manifolds through $U_*$ interchanged by $\RR$.
\begin{itemize}\setlength{\itemsep}{1pt}\setlength{\topsep}{2pt}
\item On $\R$ both are infinite dimensional. Their tangent spaces consist of square-integrable wave packets from the principal modulational band and its reflection, with decay or growth rate at least $\theta_\eps$, respectively.
\item On $\mathbb T_{N_\eps}$ each has real dimension two. The growing directions form a conjugate pair of simple modes of Floquet exponents $\pm1/N_\eps$.
\end{itemize}
The dynamics on each manifold are analytically conjugate to their linear part. Each orbit lifts to an Euler solution and satisfies $\|w(t)\|_{X^s}=o(e^{-\theta_\eps|t|})$ in the direction of convergence. On the line this limit holds for each fixed orbit and fails to be uniform on any small parameter ball about zero. Conversely, every classical solution that stays sufficiently small on the corresponding half-line and satisfies \eqref{eq:rate} with $\theta=\theta_\eps$ lies on that manifold.
\end{mainthm}

For $\theta>0$ put
\[
 E_\theta(\mu)=\bigoplus_{\substack{\lambda\in\sigma(L_\mu)\\\re\lambda\ge\theta}}
 \ker(L_\mu-\lambda)^{m_\lambda},
 \ E=E_\theta=\left(\int_{\mathfrak I}^{\oplus} E_\theta(\mu)\,d\mu\right)_{\rm real},
\]
where $m_\lambda$ is the algebraic multiplicity. On the line the integral consists of square-integrable measurable sections $v_\mu\in E_\theta(\mu)$ with Lebesgue measure. On the torus it is a direct sum over the allowed exponents. Real sections satisfy $v_{-\mu}=\overline{v_\mu}$ for $|\mu|<1/2$ (almost everywhere on the line). If $N$ is even, the endpoint condition is $v_{-1/2}=e^{ix}\overline{v_{-1/2}}$. Let $P$ be the orthogonal projection in physical $X^0$ onto $E$ and $Q=I-P$. Invariance gives $QLP=0$. Orthogonality does not imply $PL=LP$, so the block $PLQ$ remains in the graph and transverse equations.

\begin{mainthm}\label{ma:all}
Fix $s\ge12$ and a sufficiently small $\eps>0$. On the line or any $\TT$, for every $\theta>0$ the space $E$ is closed in $X^0$ and embeds continuously into each fixed $X^j$. There is a real-analytic map $h:E\to QX^s$ near zero, with $h(0)=Dh(0)=0$, such that for a sufficiently small neighborhood $E_{\rm loc}$ of zero in $E$ the formulas
\[
 K_g(z)=z+h(z),\ W_\theta^u=U_*+K_g(E_{\rm loc}),\ W_\theta^s=\RR W_\theta^u
\]
define locally invariant embedded unstable and stable manifolds tangent to $E$ and $\RR E$, respectively. As germs they consist precisely of the data for classical half-orbits satisfying \eqref{eq:rate} and $\sup_{t\in I}\|w(t)\|_{X^s}<\delta$ for one sufficiently small $\delta$ independent of $r$. These solutions are locally unique.

For either manifold, let a real-analytic graph through $U_*$ have the same tangent space. If each sufficiently close point of this graph admits a local classical trajectory in the graph, then the two germs coincide.

All root spaces at equality are included, fiberwise almost everywhere on the line. When $E=0$ the only such small half-orbit is the equilibrium. When $1/N$ is in the open Benjamin--Feir band, any positive threshold below the growth rate at $1/N$ gives nontrivial manifolds.
\end{mainthm}

The quantifier over $r$ in \eqref{eq:rate} allows for polynomial factors from Jordan blocks at the threshold. At the threshold of Theorem~\ref{ma:answer} the selected eigenvalues are simple. On the line, even in this case, no single rate $r<\theta_\eps$ suffices to characterize the graph (\sref{sec:sharp}).

On a torus as in Theorem~\ref{ma:basic}, Corollary~\ref{co:hf} and compact resolvent on finitely many fibers give $E_b=E_\gamma$ for $0<b<\gamma$ sufficiently close to $\gamma$. Fix such a $b$. For classical half-orbits that stay sufficiently small throughout $I$, the single condition $\|w(t)\|_{X^s}=O(e^{-b|t|})$ characterizes the fastest manifold locally. Indeed, it implies \eqref{eq:rate} at $\theta=b$, and Theorem~\ref{ma:all} identifies its graph with the one in Theorem~\ref{ma:basic} by uniqueness of the germ. Conversely, the linear dynamics on the fastest manifold give the bound because $(1+|t|^m)e^{-(\gamma-b)|t|}$ is bounded for every fixed integer $m\ge0$. If only the asymptotic bound is known, the same argument applies after shifting the endpoint into the small tail.

\begin{mainthm}\label{ma:peak}
For $(\mu,\eps)$ near $(0,0)$ the circle $|\lambda|=1/4$ encloses the four roots issuing from zero, counted with multiplicity. There are $\mu_0,C,\eps_0>0$ such that for $0<\eps<\eps_0$ the bound $|\re\lambda|\le C\eps^3$ holds outside this cluster for $|\mu|<\mu_0$ and on the entire fiber spectrum for $|\mu|\ge\mu_0$. Both $C$ and $\eps_0$ are independent of the collision index. The maximum over the Floquet circle is
\[
 \omega_*=\max_{\mu\in\mathfrak I,\ \lambda\in\sigma(L_\mu)}\re\lambda
          =\tfrac12\eps^2+O(\eps^3).
\]
\end{mainthm}

On a given torus the maximum can be smaller than $\omega_*$. At the period in Theorem~\ref{ma:answer}, only the conjugate pair at $\mu=\pm1/N_\eps$ exceeds the threshold. On both domains $2\theta_\eps>\omega_*$, so sums of two or more selected eigenvalues lie to the right of the spectrum. This permits analytic linearization. Local radii and evolution bounds may depend on $\eps,N,s,\theta$.

\subsection{From spectral growth to nonlinear motion}

For Euler flows in a fixed domain, Lin and Zeng \cite{LZ} construct invariant manifolds under a spectral gap condition. Lin, Wang and Zeng \cite{LWZ} treat stratified flows. For positive surface tension, the analysis of Shatah and Zeng \cite[Theorem 4.2 and the discussion after (4.8)]{SZ} includes spectrally unstable Stokes waves. In the pure-gravity problem the vector field maps $X^s$ to $X^{s-1}$, and the linearization generates no strongly continuous semigroup on $X^s$ (Appendix~\ref{sec:bad}). We therefore construct the graph directly by analytic parameterization \cite{CFL}. One resolvent estimate recovers the lost derivative. A second, of order $1/k$ at degree $k$, compensates for differentiation of the graph. To characterize trajectories we measure convergence in $X^s$ and evolve the linearized equation in the mixed space $\XX$ of \sref{sec:linear}, with orders $0$ and $1/2$ after a change of unknowns.

Shao and Yang \cite[Theorem 1.2 and Remark 1.4]{SY} allow thresholds inside the continuous spectrum for an infinite capillary jet. For a periodic gravity wave the selected and discarded Bloch growth rates may have a common limit $\theta$. In the equation for the graph, however, each term of degree $k\ge2$ involves sums of selected rates, and $k\theta>\theta$ separates these sums from the spectrum on the quotient by $E$. This gives an analytic graph (\sref{sec:X}) and a parameterization with polynomial internal dynamics (\sref{sec:Z}). For the converse, we combine a time-dependent energy for the deviation from the graph with a strict growth bound on each fixed quotient fiber. The gap in this bound may tend to zero as the fiber varies.

The leading growth profile \cite{BMV,CD} suggests the period in Theorem~\ref{ma:answer}. To count the selected directions one must also exclude growth at the scale $\eps^2$ away from the modulational cluster. The first detached spectral loop in deep water has peak growth of order $\eps^4$ \cite[Theorem 1.1]{Isola}. The expansions in \cite{BCMV} concern prescribed collision indices at finite depth, and \cite{BCMVlim} studies the deep-water limit of the leading coefficients for indices $2,3,4$. The bound $C\eps^3$ in Theorem~\ref{ma:peak} is an upper bound uniform even along sequences of indices tending to infinity as $\eps\to0^+$. We make no claim that this exponent is optimal. After a change of variables, the first two perturbation terms of the Dirichlet--Neumann remainder act on finitely many modes. Only a bounded spectral window then requires analysis of individual collisions.

\section{The surface equations and their linearization}\label{sec:water}

\subsection{Relative harmonic extension}\label{sec:flux}

Let $\Phi$ be the velocity potential in moving coordinates, harmonic in
$\{y<\eta(x)\}$ with trace $\psi$. We use the unnormalized normal flux
\[
 G(\eta)\psi=(\Phi_y-\eta_x\Phi_x)|_{y=\eta},\ B=\frac{G(\eta)\psi+\eta_x\psi_x}{1+\eta_x^2},\ V=\psi_x-B\eta_x,\ a=c-V .
\]
Thus $(V,B)$ is the trace of the fluid velocity. On a torus we require
finite Dirichlet energy per period. On the line the background already has
infinite energy, so we measure the energy of a difference. For spatially quasiperiodic data see Ifrim, Wilkening and Zhao \cite{IWZ}.

Set $\Omega=M\times(-\infty,0)$, write $D=|\partial_x|$ for the multiplier with symbol $|\xi|$, and let $P_z=e^{zD}$ denote Poisson extension to depth $-z$ for $z\le0$. Define
\[
 T_\eta(x,z)=(x,z+P_z\eta(x)),\ f=\Phi\circ T_\eta .
\]
On the line $P_z$ acts separately on periodic and localized functions.
For the fluid variables and their coefficients a subscript star denotes the background value, for instance $T_*=T_{\eta_*}$.
We impose
\[
 \nabla(f-f_*)\in L^2(\Omega),\ (f-f_*)|_{z=0}=\psi-\psi_* .
\]
The trace fixes the additive constant of the potential.

\begin{prop}\label{pr:analytic}
Let $j\in\{3,s-2,s-1,s\}$. For $w=(u,k)=(\eta-\eta_*,\psi-\psi_*)$
near zero in $X^j$, the extension is unique and
$w\mapsto\nabla(f-f_*)$ is real-analytic into $H^{j-1/2}(\Omega)$.
In particular,
\begin{equation}\label{eq:map}
 F:X^j\longrightarrow X^{j-1}\ \text{is real-analytic near zero},
 \ \NN(0)=D\NN(0)=0 .
\end{equation}
\end{prop}
\begin{proof}
Put $p=\dd_xP_z\eta$, $b=1+\dd_zP_z\eta$. Smallness of the wave and
perturbation ensures $b>1/2$. Thus $T_\eta$ is bi-Lipschitz and
\[
 \operatorname{div}(\mathsf A\nabla f)=0,\ \mathsf A=\begin{pmatrix}b&-p\\-p&(1+p^2)/b\end{pmatrix},
 \ f|_0=\psi .
\]
The matrices $\mathsf A$ and $\mathsf A_*$ are uniformly elliptic. For
$\ell=j-1/2$, the Poisson extension satisfies
\[
 \|\nabla P_z u\|_{H^\ell(\Omega)}^2
 \le C\int |\xi|\langle\xi\rangle^{2\ell}|\widehat u(\xi)|^2\,d\xi
 \le C\|u\|_{H^j}^2 .
\]
Indeed, for integer orders Plancherel reduces the estimate to integrating
$|\xi|^2e^{2z|\xi|}$ in $z$. Interpolation of the weighted Fourier spaces
and the half-space Sobolev spaces gives the intermediate orders. On a
torus the integral becomes a sum and the constant mode contributes zero.

Since $H^\ell(\Omega)$ is an algebra and the smooth background coefficients
have bounded derivatives, expansion of $1/b$ about $1/b_*$ gives an analytic
map $u\mapsto\Delta\mathsf A=\mathsf A-\mathsf A_*$ into $H^\ell(\Omega)$.
Here and below we expand the reciprocal as
$b_*^{-1}\sum_{n\ge0}(-(b-b_*)/b_*)^n$, retaining the constant term as a
multiplier.

Let $\cT_*g=\nabla d$ solve
$\operatorname{div}(\mathsf A_*\nabla d)=\operatorname{div}g$ with zero
trace. Complete the compactly supported smooth zero-trace functions in
the gradient norm. Vertical integration controls the local $L^2$ norm on
each strip of finite depth, so elements of this completion have
zero-trace representatives. Coercivity gives
$\|\nabla d\|_2\le C\|g\|_2$. For integers $m\ge1$, tangential difference
quotients yield inductively
\[
 \|\nabla\dd_x^m d\|_2
 \le C_m\left(\|\dd_x^m g\|_2+
                  \sum_{i<m}\|\nabla\dd_x^i d\|_2\right).
\]
The equation expresses $d_{zz}$ in terms of $\nabla g,\nabla d,d_{xx},d_{xz}$
with smooth bounded coefficients. Induction on total order and then on
the number of normal derivatives gives $\cT_*:H^m\to H^m$ bounded.
Interpolation gives the same conclusion at order $\ell$. On a single
background period this construction, applied after lifting $\psi_*$ by
$P_z\psi_*$, gives $\nabla f_*$ of arbitrarily high Sobolev regularity.
Its periodic extension is a smooth bounded multiplier on the strip.

Writing $f=f_*+P_z k+d$ now gives the equation in $H^\ell$
\[
 \nabla d=\cT_*\big[-\Delta\mathsf A\nabla f_*-\mathsf A\nabla P_z k
                              -\Delta\mathsf A\nabla d\big].
\]
On a sufficiently small ball the operator multiplying $\nabla d$ on the
right has norm below $1/2$. The Neumann series yields analytic dependence.
The flux difference is the trace of the vertical component of
$\Delta\mathsf A\nabla f_*+\mathsf A\nabla(P_z k+d)$, hence lies in
$H^{j-1}$. Products and inversion in the surface equations give
the asserted analyticity of $F$ since $\FF(U_*)=0$. At a fixed surface $\eta$, subtracting the extensions of $\psi_*+k$ and $\psi_*$ gives the finite-energy extension of $k$. Linearity and the same estimates give the locally
uniform bound $G(\eta):H^j\to H^{j-1}$ for arbitrary perturbation traces.

For uniqueness, a difference $d$ with zero trace and square-integrable
gradient satisfies the vertical Hardy inequality
$\|d/z\|_2\le 2\|d_z\|_2$. This follows by integration by parts on each
finite vertical interval ending at zero, dropping the term of favorable
sign at the lower end, and taking the limit. Let $\chi_R$ be a radial
cutoff on the line, or a vertical cutoff on a torus, equal to one up to
radius $R$ and zero beyond $2R$, with derivative bounded by $C/R$.
Testing the homogeneous equation with $\chi_R^2d$ produces an error
bounded by
\[
 C\|\nabla d\|_{L^2(\operatorname{supp}\nabla\chi_R)}\|d/z\|_2
 \longrightarrow0 .
\]
Ellipticity and the trace give $d=0$. The same cutoffs, followed by
zero-trace approximation on bounded sets, approximate every such $d$
in the gradient norm. Uniqueness identifies the constructions at different
regularities on their common data.
\end{proof}

\begin{remark}\label{rem:physical}
Extend the periodic background velocity to a $C_b^1$ field $W_*$ in a
fixed narrow strip above its surface, leaving it unchanged below.
The condition $\nabla(f-f_*)\in L^2(\Omega)$ is equivalent to
$\nabla\Phi-W_*\in L^2(\{y<\eta(x)\})$, independently of this extension.
Indeed,
\[
\begin{aligned}
 &\nabla(f-f_*)=DT_\eta^{\mathsf T} \big((\nabla\Phi-W_*)\circ T_\eta\big)+r,\\
 &r=(DT_\eta-DT_*)^{\mathsf T}(W_*\circ T_*) +DT_\eta^{\mathsf T}(W_*\circ T_\eta-W_*\circ T_*).
\end{aligned}
\]
The gradient estimate for the Poisson extension at order zero bounds the first
term of $r$. Below a horizontal line beneath the troughs, expand the
background potential in Fourier series. Finite energy per period excludes
the growing exponentials and the linear part of the zero mode. Thus the
background velocity and its derivatives decay exponentially with depth.
The other term of $r$ is bounded by $C m(z)|P_z u|$ for some
$m\in L^2(\R_-)$. Since $\sup_{z<0}\|P_z u\|_2\le\|u\|_2$, we have
$\|r\|_2\lesssim\|u\|_{H^{1/2}}$. A bi-Lipschitz change of variables
proves the assertion.
\end{remark}

\subsection{The good unknown and recovery of the Euler flow}\label{sec:good}

\begin{lem}\label{le:good}
Let $j\in\{s-1,s\}$ and take $U=U_*+w$ with $w$ small in $X^j$. For a direction $d=(u,k)\in X^{j-1}$, put $Z_Ud=(u,v)$, where $v=k-Bu$ is the good unknown. Write $G=G(\eta)$ and let $\delta$ denote differentiation along $U+\tau d$ at $\tau=0$ at order $j-1$. Then
\[
 \delta(G\psi)=Gv-\dd_x(Vu),\ D\FF(U)d=\binom{(au)_x+Gv}{ak_x-u+B(Gv-V_xu)} .
\]
At a fixed reference state,
\[
 Z_U D\FF(U) Z_U^{-1}
 =\begin{pmatrix}\dd_x(a\,\cdot)&G(\eta)\\-(1-aB_x)&a\dd_x\end{pmatrix}.
\]
These identities hold in $X^{j-2}$ for the vector equations and in $H^{j-2}$ for the flux derivative. Indeed $B-B_*\in H^{j-1}$, so the shear and its inverse are bounded on $X^{j-1}$ and $X^{j-2}$. At $U_*$ the linear identity extends by density to $X^l\to X^{l-1}$ for every real $l$, by the uniform smoothing estimate for $G_{*,\mu}-D_\mu$ in \sref{sec:bloch}.
\end{lem}
\begin{proof}
For smooth data, differentiating at fixed physical position gives
\[
 (\delta\Phi)\circ T_\eta=\delta f-(P_z u)f_z/b .
\]
Its gradient belongs to $L^2(\Omega)$. For $\delta f$ this follows from
Proposition~\ref{pr:analytic}. For the product use the Poisson extension estimate,
boundedness of $P_z u$ and $\sup_z\|P_z u\|_2\le\|u\|_2$. In fact
$\nabla(f_z/b)$ is an $L^2$ correction to a periodic term that decays
exponentially by Remark~\ref{rem:physical}. Differentiating on compact
subsets of the fluid shows that $\delta\Phi$ is harmonic. Its trace is
$k-Bu$, so its flux is $G(\eta)v$ by uniqueness. The variation of the
boundary and of the normal contributes
\[
 (\Phi_{yy}-\eta_x\Phi_{xy})|_{y=\eta}\,u-Vu_x=-\dd_x(Vu)
\]
by harmonicity. Since
\[
 (1+\eta_x^2)\delta B=Gv-V_xu+\eta_x(k_x-Bu_x),
\]
differentiating \eqref{eq:water} gives the stated derivative. Subtract $B$
times the first row from the second and put $k=v+Bu$ to get
the conjugated matrix. For the passage to finite regularity, the pairs of orders $(j,j-1)$ are $(s,s-1)$ and $(s-1,s-2)$, both covered by Proposition~\ref{pr:analytic}. Approximate $w$ in $X^j$ and $d$ in $X^{j-1}$ by smooth perturbations. The trace velocities converge after subtraction of the background in $H^{j-1}$, and $v$ converges in $H^{j-1}$. The map
\[
 (\eta-\eta_*,v)\longmapsto G(\eta)v\ \text{from}\ H^{j-1}\times H^{j-1}\ \text{to}\ H^{j-2}
\]
is continuous near zero by Proposition~\ref{pr:analytic}. Indeed, subtract the fluxes at traces $\psi_*+v$ and $\psi_*$ for the same surface, and use linearity in $v$ for arbitrary traces. The derivative on the left converges at the same order by \eqref{eq:map} at $j-1$. For $d\in X^j$ it agrees with the derivative at order $j$ after inclusion, since both are limits of the same difference quotients. This argument requires smallness of the reference perturbation only in $X^j$.
\end{proof}

Write $Z_*=Z_{U_*}$ and $q_*=1-a_*B_*'$. Both $a_*$ and $q_*$ are
bounded away from zero for small amplitude. When the reference state
moves, differentiating $v=k-Bu$ contributes the additional term $-B_tu$
to the second equation.

\step{Recovery of the Euler flow.}
For a classical solution, Proposition~\ref{pr:analytic}
at level $s-1$ gives $\nabla f_t\in C(I;H^{s-3/2}(\Omega))$ and
$f_t|_0=k_t$ in moving coordinates. Vertical integration recovers $f_t$
on each strip of finite depth. In moving coordinates the laboratory time derivative at fixed physical position is $D_{\rm lab}=\partial_t-c\partial_x$. Its action on the potential pulls back to
\[
 (D_{\rm lab}\Phi)\circ T_\eta
 = f_t-(P_z\eta_t) f_z/b-c\,\Phi_x\circ T_\eta .
\]
Here $f_t$ and $\eta_t$ are moving-frame derivatives. By \eqref{eq:water},
\[
 D_{\rm lab}\eta=B-\eta_x V,\ (D_{\rm lab}\Phi)|_{y=\eta}=D_{\rm lab}\psi-BD_{\rm lab}\eta =-\eta-(V^2+B^2)/2 .
\]
The pressure $\mathfrak p=-D_{\rm lab}\Phi-|\nabla\Phi|^2/2-y$ vanishes on the surface. Its gradient gives the Euler momentum equation, and the first
identity is the kinematic boundary condition. Harmonicity gives
incompressibility and irrotationality.

To check classical regularity, put $W=(f_x-p f_z/b,f_z/b)$ and denote
its background value by $W_*^{\rm flat}$. By the two highest levels of
Proposition~\ref{pr:analytic},
\[
 W-W_*^{\rm flat}\in C(I;H^{s-1/2}(\Omega))
                      \cap C^1(I;H^{s-3/2}(\Omega)).
\]
The time derivative of velocity at fixed laboratory position pulls back to
$W_t-cW_x-(P_z\eta_t-cp)W_z/b$. These formulas give continuity of every
term of the momentum equation up to the surface. At depth the background
terms decay exponentially. For the perturbation, Sobolev embedding on
translated unit strips gives uniform decay from the vanishing Sobolev
tails. This decay is uniform on compact time intervals by compactness of
the time image in the indicated spaces. Consequently velocity tends to
zero and $\nabla\mathfrak p+(0,1)\to0$ as $y\to-\infty$.

Returning to moving coordinates gives $\eta_t-a\eta_x=B$. With
$n=(-\eta_x,1)/\sqrt{1+\eta_x^2}$, the vertical momentum equation and
the zero pressure trace imply
\[
 B_t-aB_x=-1-\mathfrak p_y|_{y=\eta},\ -\partial_n\mathfrak p=\sqrt{1+\eta_x^2}\,(1+B_t-aB_x)>0 .
\]
Indeed $B_t=DB(U)F(w)$, and the analytic estimates give
$\|1+B_t-aB_x-q_*\|_{H^{s-2}}\lesssim\|w\|_{X^s}$.
After shrinking the ball, the factor in parentheses is at least
$\inf q_*/2$. This interpretation of the Taylor sign applies along
solutions. For the moving reference states used later we will estimate
the coefficient directly.

\subsection{Conformal coordinates and the Dirichlet--Neumann operator}\label{sec:branch}

\begin{lem}\label{le:stokes}
Fix $0<\alpha<1$. The background depends real analytically on the
amplitude. There are $r,M_1>0$ such that for $|\eps|\le r$ and
$0\le j\le4$,
\[
 \|\partial_\eps^j(\eta_*,\psi_*)\|_{C^{19,\alpha}}
  +|\partial_\eps^j c|+\|\partial_\eps^j a_*\|_{C^{18,\alpha}}
 \le j!\,M_1 r^{-j}.
\]
The constants are independent of the Floquet exponent, period multiple
and collision index. Any prescribed higher finite orders may be used.
\end{lem}
\begin{proof}
Fix $\sigma>0$, $m=7/2$ and use the norm
$\|f\|_{\sigma,m}^2=\sum_n e^{2\sigma|n|}\langle n\rangle^{2m}
|\widehat f_n|^2$. The branch in \cite[Theorem~2.1, (2.7)--(2.8)]{BMV}
is analytic in this space. See also \cite[Theorem~1.3 and \S3]{DNO}
with gravity and fundamental wave number equal to one. The stationary
equations agree with \eqref{eq:water}, including the Bernoulli constant.

For every integer $l\ge0$, Cauchy--Schwarz gives
\[
 \|f\|_{C^{l,\alpha}}\le C_{l,\alpha}
 \left(\sum_n\langle n\rangle^{2(l+\alpha-m)}e^{-2\sigma|n|}\right)^{1/2}
 \|f\|_{\sigma,m}.
\]
The stationary kinematic and Bernoulli conditions yield
\[
 B_*=-a_*\eta_*',\ a_*^2=\frac{c^2-2\eta_*}{1+(\eta_*')^2}.
\]
In the analytic algebra of order $m-1$ take the square root near one.
Choose $r$ so the closed complex disk of radius $2r$ lies in the domain
of these analytic maps. Cauchy's estimates on disks of radius $r$ give
the bounds, with $M_1$ the sum of the corresponding suprema on the
larger disk.
\end{proof}

\begin{lem}\label{le:kernel}
For $\eta=\eta_*+u$ with $\|u\|_{H^s}$ small, the flux acting on
perturbation traces satisfies
\[
 G(\eta)=D+R_\eta,\ \|R_\eta\|_{L^2\to H^1}\le C,\ \|R_\eta-R_*\|_{L^2\to L^2}\le C\|u\|_{H^s},
\]
where $R_*=R_{\eta_*}$. The formula extends the flux on perturbation traces to a bounded map $G(\eta):L^2\to H^{-1}$. This extension by continuity makes no assertion about the Dirichlet energy of the harmonic extension of an arbitrary $L^2$ trace.
\end{lem}
\begin{proof}
The Hilbert transform $\mathcal H$ has symbol $-i\,\operatorname{sgn}\xi$, zero at the
origin. Writing $\id(x)=x$, the background conformal coordinate is $\kappa_*=\id+p_{\rm cf}$ with
$p_{\rm cf}=\mathcal H(\eta_*\circ\kappa_*)$ as in \cite[before (2.12)]{BMV}.
It is smooth. Indeed, starting with the small $H^8$ solution,
differentiation gives
\[
 (I-\mathcal H M_{\eta_*'\circ\kappa_*})p_{\rm cf}'
      =\mathcal H(\eta_*'\circ\kappa_*),
\]
where $M_f$ denotes multiplication by $f$. The operator on the left is
invertible on $L^2$ since $\|\eta_*'\|_\infty<1$. If its coefficient
belongs to $H^d$ on the basic period, $d\ge 2$ an integer, the inverse
preserves $H^d$. This follows by successive difference quotients, using
the same $L^2$ inverse on the top derivative and the one-dimensional
product estimates on the remaining terms. Iteration gives smoothness.

For the perturbed boundary solve for $\kappa_\eta=\kappa_*+\rho$ by
\[
 \rho=\mathcal H\big[(\eta_*+u)\circ(\kappa_*+\rho)
                                      -\eta_*\circ\kappa_*\big].
\]
On the line the difference inside the brackets is formed first. It is
$C^1$ from a neighborhood of zero in $H^{12}\times H^8$ to $H^8$.
For the periodic term use
$\rho\int_0^1\eta_*'\circ(\kappa_*+t\rho)\,dt$.
For the perturbation the derivatives in $u,\rho$ are respectively
composition by $\kappa_\eta$ and multiplication by $u'\circ\kappa_\eta$.
The chain rule and change of variables bound these maps, and the
spare derivatives of $u$ give continuity in operator norm by integration
along the segment of diffeomorphisms. The derivative of the implicit
equation in $\rho$ at zero is the invertible operator above, now with a
smooth periodic coefficient also on the line. The implicit function
theorem gives $\|\rho\|_{H^8}\le C\|u\|_{H^s}$.

The complex displacement $\kappa_\eta-\id+i\eta\circ\kappa_\eta$ has only
negative frequencies apart from a possible constant. Its Poisson
extension to the lower half-plane is holomorphic, with derivative
bounded by $1/2$ for small data. Adding the identity gives a bi-Lipschitz
conformal map. The displacement is bounded and the boundary maps onto
the given graph. The image of the interior lies below the graph and is
both open and relatively closed there, by the inverse Lipschitz bound.
This also proves the periodic assertion on taking a lift. Conformal
invariance of Dirichlet energy and uniqueness in
Proposition~\ref{pr:analytic} give, first for smooth traces $f$ (compactly
supported on the line),
\[
 (G(\eta)f)\circ\kappa_\eta=(\kappa_\eta')^{-1}D(f\circ\kappa_\eta).
\]

Let $y=\kappa_\eta^{-1}$. Since $D=\dd_x\mathcal H$, the remainder on the line
has kernel
\[
 \frac{1}{\pi}\dd_x\left(\frac{y'(z)}{y(x)-y(z)}-\frac1{x-z}\right).
\]
The ratio of the left and right cutoffs in the transformed principal
value tends to one. For $h=x-z$ write $A=\int_0^1 y'(z+th)\,dt$.
The expression in parentheses equals
$-A^{-1}\int_0^1(1-t)y''(z+th)\,dt$. This removes the pole and bounds
the kernel and its first $x$ derivative locally, with Lipschitz dependence
on the displacement in $C^5$. Inversion of the coordinate map gives
$\|y-\kappa_*^{-1}\|_{C^5}\le C\|\rho\|_{H^8}$ by differentiating
$\kappa_\eta\circ y=\id$. For $|h|\ge1$ the differentiated kernels and their
first derivatives are $O(|h|^{-2})$ by the lower Lipschitz bound, and
the difference from the background gains a factor $C\|u\|_{H^s}$.
Schur's test gives the two bounds. On $\TT$ replace $1/t$ by
$(2N)^{-1}\cot(t/(2N))$ in both fractions before differentiation.
The singular parts agree in a local lift. Outside a fixed diagonal strip the
arguments stay away from the poles, so the kernels and their first $x$
derivatives are bounded and Lipschitz in the $C^5$ displacement. By
density, $G(\eta)=D+R_\eta$ now extends from $L^2$ to $H^{-1}$ as a
bounded operator. This step does not require finite Dirichlet energy for
an arbitrary $L^2$ trace.
\end{proof}

\subsection{Bloch fibers and the modulational band}\label{sec:bloch}

Write each real frequency uniquely as $k+\mu$ with $k\in\mathbb Z$,
$\mu\in\mathfrak I$. Taking $\widehat w(k+\mu)$ as the $k$th Fourier
coefficient on the basic period identifies the complexified $X^j$ with
the direct integral of the complex periodic spaces $X^j_\mu$, weighted by $\langle k+\mu\rangle^j$ on mode $k$. The weights
$\langle k+\mu\rangle^j$ and $\langle k\rangle^j$ are uniformly
equivalent. On $\TT$ the integral is a finite sum over $\mu N\in\mathbb Z$
with the Plancherel normalization. Conjugation pairs $\mu$ with $-\mu$,
using an integer frequency shift at the identified endpoints. Fiber
estimates below are uniform in $\mu$ unless indicated otherwise.

Write $\partial_\mu=\dd_x+i\mu$, let $D_\mu$ have symbol $|k+\mu|$ and
let $H_\mu$ have symbol $-i\,\operatorname{sgn}(k+\mu)$. The composition
operator on periodic representatives is $C_\mu f=e^{i\mu p_{\rm cf}}f\circ\kappa_*$.
Write $G_{*,\mu}$ for the fiber of $G(\eta_*)$ and $[A,B]=AB-BA$ for a commutator. The conformal formula gives
\[
G_{*,\mu}=C_\mu^{-1}M_{1/\kappa_*'}D_\mu C_\mu,\ G_{*,\mu}-D_\mu=C_\mu^{-1}M_{1/\kappa_*'}\partial_\mu[H_\mu,C_\mu].
\]
The first identity follows by composition in the Fourier integral for
compact frequency support and then by density. The second uses
$\partial_\mu C_\mu=M_{\kappa_*'} C_\mu\partial_\mu$.
The commutator only connects frequencies of opposite sign or a zero
frequency to a nonzero one. For these entries the phase
$(l+\mu)\kappa_*(x)-(k+\mu)x$ has derivative of modulus at least
$c_1(|k+\mu|+|l+\mu|)$, $c_1>0$. Repeated integration by parts in
the periodic integral gives decay of arbitrary order in $|k|+|l|$.
Thus $G_{*,\mu}-D_\mu$ is uniformly smoothing.

Also $\|G_{*,\mu}-G_{*,\nu}\|_{H^j\to H^j}\le C_j|\mu-\nu|$.
In the first identity separate $D_\mu-D_\nu$ and use
$C_\mu=M_{e^{i(\mu-\nu)p_{\rm cf}}}C_\nu$. The remaining commutator with
$D_\nu$ is controlled by the first frequency difference times the
rapidly decreasing Fourier coefficients of $e^{i(\mu-\nu)p_{\rm cf}}-1$.
This argument handles the jump of the Hilbert symbol at zero.

Lemma~\ref{le:good} gives the fiber operator in the good unknowns,
\begin{equation}\label{eq:fib}
 Z_* L_\mu Z_*^{-1}=
 \begin{pmatrix}\partial_\mu(a_*\,\cdot)&G_{*,\mu}\\
                  -q_*&a_*\partial_\mu\end{pmatrix}.
\end{equation}
Put $\widetilde a=(a_*\circ\kappa_*)/\kappa_*'$ and
$\widetilde q=(q_*\circ\kappa_*)/\kappa_*'$. Conjugation by
$\operatorname{diag}(\kappa_*' C_\mu,C_\mu)$ gives
\[
 \begin{pmatrix}\partial_\mu(\widetilde a\,\cdot)&D_\mu\\
                 -\widetilde q&\widetilde a\partial_\mu\end{pmatrix}.
\]
This is the operator in \cite[(2.10)--(2.14), (2.18)]{BMV}, where our
$Z_*$ corresponds to their $Z^{-1}$. By \cite[Theorems~1.1 and~2.3]{BMV},
the four-dimensional cluster near zero has a simple growing eigenvalue $\lambda_+(\mu,\eps)$
for $0<\mu<\underline\mu(\eps)=2\sqrt2\,\eps(1+O(\eps))$. Its growth
rate $g_\eps(\mu)=\re\lambda_+(\mu,\eps)$ satisfies
\begin{equation}\label{eq:bfg}
 g_\eps(\mu)^2=\frac{\mu^2}{64}
 \left[8\eps^2(1+r_0(\eps,\mu))-\mu^2(1+r_0'(\eps,\mu))\right],
 \ r_0,r_0'=O(\eps+|\mu|).
\end{equation}
Here $r_0'$ denotes a second analytic remainder. The other member of the pair has opposite real part, and the remaining roots in the cluster are imaginary. Near zero the pair is also imaginary outside the band. Negative exponents follow by conjugation. We extend $g_\eps$ by zero to the rest of $[0,1/2]$. Uniformly for $1\le x=\mu/\eps\le9/4$,
\[
 \eps^{-2}g_\eps(\mu)=x\sqrt{8-x^2}/8+O(\eps)
   \ge\sqrt7/8-O(\eps)>3/10 .
\]
In particular $1/N_\eps=2\eps+O(\eps^2)$ and $g_\eps(1/N_\eps)=\eps^2/2+O(\eps^3)$ for the period in Theorem~\ref{ma:answer}.

\subsection{Resolvent bounds and the energy space}\label{sec:linear}

\begin{lem}\label{le:sector}
Fix $j\in\R$ and $0\le M_0<\infty$. Realize $L_\mu$ on $X^j_\mu$
with domain $X^{j+1}_\mu$. For $\re\zeta>0$,
$|\im\zeta|\le M_0\re\zeta$ and $|\zeta|$ sufficiently large,
\[
 \|(\zeta-L_\mu)^{-1}\|_{X^j\to X^{j+1}}
   +|\zeta|\|(\zeta-L_\mu)^{-1}\|_{X^j\to X^j}\le C_{j,M_0}.
\]
The bounds hold uniformly on the fibers for small amplitudes and also
on the full space. Each fiber operator is closed with compact resolvent.
Its spectrum and generalized eigenspaces are independent of $j$.
\end{lem}
\begin{proof}
In \eqref{eq:fib} straighten the transport by setting
\[
 c_0=\av{a_*^{-1}}^{-1},\ y'=c_0/a_*,\ y(0)=0,\ x=\kappa(y),
\]
where brackets denote the periodic mean. On quasiperiodic functions
apply $(u,v)\mapsto(\kappa' u\circ\kappa,v\circ\kappa)$, then remove
$e^{i\mu y}$. This turns both diagonal entries into $c_0\partial_\mu$.
The changes and their inverses are uniformly bounded at each fixed
order by the chain rule, duality and interpolation. The transport
coordinate $\kappa$ differs from the conformal coordinate $\kappa_*$.
In the indicated sector,
\[
 |\zeta-i c_0(k+\mu)|\ge c_{M_0}(|\zeta|+c_0|k+\mu|).
\]
Returning to the good variables, let $R_1,R_2$ denote the resolvents
of the two diagonal entries. Each is $O(|\zeta|^{-1})$ at equal order
and $O(1)$ with a gain of one derivative. If the lower left entry is
omitted, the off-diagonal part of the triangular resolvent is
$R_1G_{*,\mu}R_2$. For the two estimates apply these operators from
right to left along
\[
 H^j\to H^j\to H^{j-1}\to H^j,\ H^j\to H^{j+1}\to H^j\to H^{j+1},
\]
respectively. The missing entry $-q_*$ is bounded at equal order, so
a Neumann series restores it for large $|\zeta|$. Conjugation by the
shear proves both bounds. The inverses are locally continuous
in $\mu$ and their direct integral is a two-sided inverse.

At a common resolvent point the gain of one derivative gives graph
norm equivalence, hence closedness. The fiber domain embeds compactly
in the base space. In a root chain, once the preceding member is smooth,
the second row of \eqref{eq:fib} improves the regularity of $v$ by one
order and the first then improves that of $u$ by one order. Starting
with the eigenvector and iterating proves smoothness of the whole
chain. Compact resolvent now implies the spectral assertion.
\end{proof}

\step{Evolution in the mixed norm.}
Let $\EE=L^2\times H^{1/2}$ in good variables and give
$\XX=Z_*^{-1}\EE$ the pullback norm in physical variables. We also use $\XX$ for the corresponding space on a single fiber. On periodic representatives take $\Lambda$ to be the multiplier with symbol $\langle k\rangle$, independent of $\mu$.

\begin{lem}\label{le:group}
On $\XX$ the fiber operator $L_\mu$ generates a strongly continuous
group $S_\mu(t)$ with generator domain $Z_*^{-1}(H^1\times H^{3/2})$.
The group is continuous in $\mu$ in operator norm, uniformly for $t$
in bounded intervals. This realization has the same fiber spectrum and
root spaces as those of Lemma~\ref{le:sector}.
\end{lem}
\begin{proof}
Conjugate \eqref{eq:fib} by
$\operatorname{diag}(\sqrt{q_*},\Lambda^{1/2})$ to obtain on $(L^2)^2$
\[
 (a_*\dd_x+a_*'/2)I+J S+\mathcal K_\mu,\ J=\begin{pmatrix}0&1\\-1&0\end{pmatrix},\ S=\tfrac12(\sqrt{q_*}\Lambda^{1/2}+\Lambda^{1/2}\sqrt{q_*}).
\]
Here $\mathcal K_\mu$ is bounded and norm continuous in $\mu$. Indeed,
$G_{*,\mu}-\Lambda$ is bounded and norm continuous on $L^2$ by the
fiber formula. The operators
$[\Lambda^{1/2},a_*]\dd_x\Lambda^{-1/2}$ and
$[\Lambda^{1/2},\sqrt{q_*}]$ are bounded by the Fourier difference
estimate
\[
 \big|\langle k\rangle^{1/2}-\langle l\rangle^{1/2}\big|
 \le |k-l|/(\langle k\rangle^{1/2}+\langle l\rangle^{1/2})
\]
and smoothness of the coefficients.

The unitary change $h\mapsto\sqrt{\kappa'}\,h\circ\kappa$ carries
$i(a_*\dd_x+a_*'/2)$ to $ic_0\dd_x$ on $H^1$. The operator $iJS$ is
symmetric on $(H^1)^2$ and
$\|JSy\|_2\le\delta\|y\|_{H^1}+C_\delta\|y\|_2$ for every $\delta>0$.
Thus Kato--Rellich and Stone's theorem apply to the principal part.
The bounded perturbation theorem gives the group \cite{Kato,EN}.
Transforming back gives the stated domain, with graph norm uniformly
equivalent to its domain norm. The bounded perturbation formula with
$\mathcal K_\mu-\mathcal K_\nu$ proves the asserted norm continuity. The group has a
nonempty generator resolvent set, and compact embedding of the fiber
domain gives compact resolvent. The same row-by-row regularity argument
as in Lemma~\ref{le:sector} identifies all root spaces.

The groups are uniformly bounded on compact time intervals.
Their direct integral therefore defines a strongly continuous group
$S(t)$ on the full $\XX$. The uniform graph norm equivalence identifies
its generator domain with $Z_*^{-1}(H^1\times H^{3/2})$ on $M$, as
can also be seen by integrating the fiber resolvents at a common large
positive real point.
\end{proof}

\Needspace{10\baselineskip}
\section{Strong manifolds on a fixed subharmonic torus}\label{sec:energy}

To prove that a fastest growing mode exists, we exclude large spectral parameters at any fixed positive growth rate.

\subsection{Cancellation in a time-dependent energy}

On the line, a torus or a single Bloch fiber consider
\begin{equation}\label{eq:moving}
 u_t=(au)_x+Dv+Rv+f,\ v_t=av_x-qu+g .
\end{equation}
Take real positive coefficients $a,q$ with the spatial regularity specified below and $q$ continuously differentiable in time with values in $L^\infty$. On a single fiber the coefficients are $2\pi$-periodic in space. Let $R$ be uniformly bounded on $L^2$. Set
\[
 m=\sqrt{a_*/q_*},\ 2l=a_*m',\ \xi=\|a-a_*\|_{C^4}+\|q-q_*\|_{C^1}+\|q_t\|_\infty .
\]
On the line the coefficient norms include uniform bounds on the
indicated derivatives. Write $(h,k)_{\rm r}=\re\int h\overline{k}\,dx$
and define
\[
 H^2=\B_t(u,v)=(mqu,u)_{\rm r}+(mv,Dv)_{\rm r}
                        +2(lu,v)_{\rm r}+C_0\|v\|_2^2 .
\]
On a fiber replace $D$ by $D_\mu$ and derivatives on the unknowns by
$\partial_\mu$. Primes on coefficients denote ordinary derivatives,
so $\partial_\mu(af)=a'f+a\partial_\mu f$. We use the full complex
inner product for weak convergence.

\begin{lem}\label{le:energy}
Fix $C_0$ sufficiently large. For $\xi$ small,
$H\asymp\|(u,v)\|_\EE$ and smooth solutions of \eqref{eq:moving} satisfy
\begin{equation}\label{eq:energy}
 |\B_t'|\le C\xi\B_t+C H(\|v\|_2+\|f\|_2+\|g\|_{H^{1/2}}).
\end{equation}
The constants depend only on $C_0$, fixed coefficient bounds and positive
lower bounds at the background, a bound for $\|R\|_{2\to2}$ and the
underlying space. They are uniform on the Bloch fibers.
\end{lem}
\begin{proof}
Move half a derivative from $Dv$ to $mv$. The result is
$(mD^{1/2}v,D^{1/2}v)_{\rm r}$ up to an error bounded by
$C\|v\|_2\|D^{1/2}v\|_2$, since the periodic multiplier $m$ has
summable Fourier coefficients with a half-order weight. Young's
inequality absorbs this error and the cross term. On fibers,
$\|v\|_2+\|D_\mu^{1/2}v\|_2$ is uniformly equivalent to the periodic
$H^{1/2}$ norm.

Put $T_a=[D,a]\dd_x-a'D$ and $j=Rv+f$. In this calculation all
parentheses denote the real pairing above. Differentiating both slots
of $(mv,Dv)$, the transport terms give
\[
 (ma v_x,Dv)+(mv,D(av_x))=-(am'v,Dv)+(mv,T_a v).
\]
The terms involving $-qu$ give $-2(mqu,Dv)-(qu,[D,m]v)$.
The first cancels the flux contribution from $(mqu,u)$. To verify the transport identity above, write
\[
 D(av_x)=a(Dv)_x+a'Dv+T_a v .
\]
Integrating the first summand against $mv$ cancels the terms with $v_x$ and $a'$, leaving only the term with $m'$ and the remainder. On a fiber the two terms containing $i\mu$ in the cross term cancel before integration,
\[
 \re\big(\partial_\mu(au)\overline v+au\,\overline{\partial_\mu v}\big)
 =\dd_x\re(au\overline v).
\]
Thus
\[
\begin{aligned}
 \B_t'={}&(A_1u,u)+(A_2v,Dv)-2(l'a u,v)-C_0(a'v,v)-2C_0(qu,v)+(mv,T_a v)\\
 &-(qu,[D,m]v)+2(mqu+lv,j)+(2mDv+[D,m]v+2lu+2C_0v,g),\\
 A_1={}&m q_t+mq a'-a(mq)'-2lq,\ A_2=-am'+2l .
\end{aligned}
\]
At the background $A_2=0$ and
\[
 \frac{A_1}{mq_*}=a_*'-a_*q_*'/q_*-2a_*m'/m=0 .
\]
Hence $\|A_1\|_\infty+\|A_2\|_{C^1}\lesssim\xi$. Multiplication by
$A_2$ on $H^{1/2}$ costs at most $C\|A_2\|_{C^1}$ by interpolation.

On a fiber the matrix entry of $T_a$ from frequency $\eta$ to
$\zeta$ equals
$i(|\zeta|\eta-\zeta|\eta|)\widehat a(\zeta-\eta)$.
It vanishes for like signs and is bounded by
$2|\zeta-\eta|^2|\widehat a(\zeta-\eta)|$ otherwise.
The second absolute Fourier moment of a periodic $C^4$ coefficient
is finite. The same argument on the torus uses its frequency lattice.
For $[D,m]$ the first moment suffices, also on the line since $m$ is
periodic.

On the line $T_a=\partial_x[\mathcal H,a]\partial_x$.
For compactly supported smooth inputs, remove the pole in the
difference quotient and integrate by parts to obtain the kernel
\[
 K_a(x,z)=
 \frac{a'(x)+a'(z)-2(a(x)-a(z))/(x-z)}{\pi(x-z)^2}.
\]
The trapezoidal rule error bounds it near the diagonal by
$C\|a'''\|_\infty$. For $|x-z|\ge1$ the bound is
$C\|a\|_{C_b^1}|x-z|^{-2}$. Schur's test gives $L^2$ boundedness
without a Fourier moment assumption on $a$. All remaining terms in
the identity are controlled by Cauchy--Schwarz and
$H^{-1/2},H^{1/2}$ duality, the latter for the pairing of $mDv$ with
$g$. This proves \eqref{eq:energy}.
\end{proof}

\subsection{Localization of the spectrum away from the imaginary axis}

\begin{cor}\label{co:hf}
For a fixed background and each $\delta>0$, the fiber eigenvalues with
$|\re\lambda|\ge\delta$ lie in a common bounded disk.
\end{cor}
\begin{proof}
Fix a fiber and an eigenvalue $\lambda$ with $|\lambda|\ge1$.
In the good variables of \eqref{eq:fib}, normalize a smooth
eigenvector $(u,v)$ by $H(u,v)=1$ at the background. By
Lemma~\ref{le:energy}, $\|u\|_2+\|v\|_{H^{1/2}}\le C$ uniformly
in $\mu$. The second row gives
\[
 |\lambda|\|v\|_{H^{-1/2}}
 =\|a_*\partial_\mu v-q_*u\|_{H^{-1/2}}
 \le C\big(\|v\|_{H^{1/2}}+\|u\|_2\big)\le C ,
\]
since $\partial_\mu=\partial_x+i\mu$ maps $H^{1/2}$ to $H^{-1/2}$
uniformly and the background coefficients are smooth. Thus
$\|v\|_2^2\le\|v\|_{H^{-1/2}}\|v\|_{H^{1/2}}\le C/|\lambda|$.
Apply \eqref{eq:energy} to $e^{\lambda t}(u,v)$ at $t=0$ with
$\xi=f=g=0$ and $R=G_{*,\mu}-D_\mu$, uniformly bounded on $L^2$
by \sref{sec:bloch}. Since $\B_t(e^{\lambda t}u,e^{\lambda t}v)=e^{2t\re\lambda}$, we obtain
\[
 2|\re\lambda|\le C\|v\|_2\le C|\lambda|^{-1/2}.
\]
This proves the asserted localization.
\end{proof}

\subsection{The fastest growing space and the proof of Theorem \texorpdfstring{$\mathrm A_0$}{A0}}\label{sec:basic}

\begin{lem}\label{le:pair}
On the line or a fixed torus, two small classical solutions that agree at one time agree on their common time interval.
\end{lem}
\begin{proof}
Denote the solutions by $w$ and $b=(b_1,b_2)$, put $d=w-b=(u,k)$, and set
$v=k-B_bu$, where subscripts $b$ indicate evaluation at $U_*+b$.
Let $\delta$ bound both $X^s$ norms. By Proposition~\ref{pr:analytic} at $j=3$ and
interpolation,
\[
 d_t=DF(b)d+r,\ \|r\|_{X^2}\lesssim\|d\|_{X^3}^2
 \le\|d\|_{X^0}\|d\|_{X^6}\lesssim\delta\|(u,v)\|_\EE .
\]
We need two time derivatives of the trace velocity even though only one time derivative is assumed in the definition of a solution. The chain rule at order $s-1$ gives $b_{tt}=DF(b)b_t$. Thus $b_t=F(b)$ and $b_{tt}$ are $O(\delta)$ in $X^{s-1}$ and $X^{s-2}$, respectively. Write $\mathcal B_{\rm tr}(b)=B_b-B_*$. Proposition~\ref{pr:analytic} and the trace formulas give analytic maps $X^j\to H^{j-1}$ for $j=s,s-1,s-2$. In particular
\[
 \begin{aligned}
 &\partial_t B_b=D\mathcal B_{\rm tr}(b)b_t,\\
 &\partial_t^2 B_b=D^2\mathcal B_{\rm tr}(b)[b_t,b_t]
                       +D\mathcal B_{\rm tr}(b)b_{tt}.
 \end{aligned}
\]
Evaluating the first identity at order $s-1$ and the second at order $s-2$ bounds $B_b-B_*,\partial_t B_b,\partial_t^2 B_b$ by $C\delta$ in $H^{s-1},H^{s-2},H^{s-3}$, respectively.
By Lemma~\ref{le:good}, the moving shear gives \eqref{eq:moving} with
\[
 a=c-V_b,\ q=1-a\partial_xB_b+\partial_tB_b,\ R=R_{\eta_*+b_1},\ (f,g)=Z_{U_*+b}r .
\]
Thus $\xi\lesssim\delta$ and Lemma~\ref{le:kernel} controls $R$.
Lemma~\ref{le:energy} gives $|(H^2)'|\le C H^2$. All differentiated
pairings are justified by the stated regularity, or by spatial
approximation in the identity. Integration in both directions proves
uniqueness.
\end{proof}

\Needspace{6\baselineskip}
\begin{proof}[Proof of Theorem~\ref{ma:basic}]
There are finitely many fibers on $\TT$, and \eqref{eq:bfg} supplies a
positive growth rate. Apply Corollary~\ref{co:hf} with half that rate
and use compact resolvent on each fiber. The maximum real part
$\gamma>0$ is attained. The sum $E_{\max}$ of the full generalized
eigenspaces at that real part is nonzero, finite dimensional and
separated from the remaining spectrum by a gap in real parts.
Complexify $X=X^s$, $Y=X^{s-1}$ for the construction.

\step{The homological equation.}
Put $m=\dim_{\mathbb C}E_{\max}$. Choose an isomorphism $\iota_m:\mathbb C^m\to E_{\max}$ with $L\iota_m=\iota_m A_m$,
where $A_m=\operatorname{diag}(\lambda_1,\ldots,\lambda_m)+D_m$
is in scaled Jordan form with nilpotent part $D_m$. Choose real chains for real roots and
conjugate chains for conjugate roots. For a multi-index $\alpha\in\mathbb N_0^m$ with $|\alpha|=k\ge2$ put
$\zeta_\alpha=\sum_i\alpha_i\lambda_i$. Since
$\re\zeta_\alpha=k\gamma$ and
$|\im\zeta_\alpha|\le k\max_i|\im\lambda_i|$,
\[
 \|(\zeta_\alpha-L)^{-1}\|_{Y\to X}\le C,\ \|(\zeta_\alpha-L)^{-1}\|_{X\to X}\le C/k .
\]
For high degrees this follows from Lemma~\ref{le:sector}. For the
finitely many remaining sums it follows from $\re\zeta_\alpha>\gamma$,
the graph norm estimate and consistency of the two realizations.
The constant is independent of the chain scaling. Scale the chains,
keeping conjugate scalings equal, so the maximum absolute row sum of
$D_m$ is $\delta_0<1/(2C)$.

For a homogeneous polynomial $p(z)=\sum_{|\alpha|=k}p_\alpha z^\alpha$
use $|p|_V=\sum_\alpha\|p_\alpha\|_V$. Let $T$ apply
$(\zeta_\alpha-L)^{-1}$ coefficientwise. Since the derivative
multiplicities of each monomial sum to $k$,
\[
 |\mathcal D p|_X\le k\delta_0|p|_X,\ \mathcal D p=Dp(z)D_m z .
\]
Consequently $|T\mathcal Dp|_X\le C\delta_0|p|_X$. The map
$p\mapsto Dp(z)A_m z-Lp$ has two-sided inverse
$(I+T\mathcal D)^{-1}T$ of norm at most $2C$ from $Y$ coefficients
to $X$ coefficients.

\step{Convergence and orbits.}
Write $K=\sum_{k\ge1}K_k$, where $K_1(z)=\iota_m z$. We denote the homogeneous term of degree $k$ by $[p]_k(z)=[t^k]p(tz)$, with $[t^k]$ extracting the coefficient of $t^k$. We use $N_j=D^j\NN(0)/j!$ and $N_j[x^j]=N_j[x,\ldots,x]$. Apply this inverse at each degree $k\ge2$
to $[\NN(K)]_k$, which uses only lower degrees. By local complexification
of Proposition~\ref{pr:analytic} and polarization,
$\NN(x)=\sum_{j\ge2}N_j[x^j]$ with
$M(t)=\sum_{j\ge2}\|N_j\|t^j$ of positive radius of convergence.
Absolute coefficient sums are submultiplicative under multilinear
composition. The analytic solution of
\[
 U=|K_1|_X t+2C M(U),\ U(0)=0
\]
therefore majorizes $\sum_k |K_k|_X t^k$ coefficientwise by induction.
The series converges on a small polydisk, and termwise differentiation
on smaller polydisks gives $DK(z)A_m z=F(K(z))$ in $Y$.

Put $\mathfrak c z=\iota_m^{-1}\overline{\iota_m z}$. Uniqueness at every degree
gives $K(\mathfrak c z)=\overline{K(z)}$. For
$\iota_m^\dagger=(\iota_m^*\iota_m)^{-1}\iota_m^*$ use the physical $X^0$ inner product.
Then $\iota_m\iota_m^\dagger$ commutes with conjugation and is the orthogonal
projection onto $E_{\max}$. On the fixed space of $\mathfrak c$,
$\iota_m^\dagger K$ has derivative the identity at zero. Its local analytic
inverse gives a graph chart, proving that the real restriction of $K$
is an embedding tangent to the real part of $E_{\max}$.

Finally $\|e^{-\tau A_m}\|\le C_m(1+\tau^{m-1})e^{-\gamma\tau}$
for $\tau\ge0$. In the equivalent norm
$|z|_\#=\sup_{t\le0} e^{-\gamma t/2}|e^{tA_m}z|$ one has
$|e^{tA_m}z|_\#\le e^{\gamma t/2}|z|_\#$ for $t\le0$.
A small ball therefore gives solutions $K(e^{tA_m}z)$ for all
negative times with exponential convergence. The same formula
gives forward solutions while the parameters stay in the chart.
Lemma~\ref{le:pair} gives uniqueness, and \sref{sec:good} recovers
the Euler flow. Reversal of time and application of $\RR$ give the
stable manifold. Since $L\RR=-\RR L$, the corresponding root spaces
are precisely those of fastest decay.
\end{proof}

\Needspace{10\baselineskip}
\section{Two constructions at a positive spectral threshold}\label{sec:construct}

Fix $\theta>0$ and return to either spatial domain. A spectral contour need not separate $E$ from its complement. On each small interval of Floquet exponents we first enclose a larger cluster, then select the required directions inside it. Only after passing to the quotient do we solve the nonlinear invariance equation.

\subsection{Local spectral clusters and measurable projections}\label{sec:quotient}

Fix a fiber $\mu_c$ and choose $0<\varkappa<\theta$ avoiding the real
parts of its spectrum. By Corollary~\ref{co:hf} and compact resolvent,
the generalized eigenspaces with $\re\lambda>\varkappa$ have finite
total dimension. By \sref{sec:bloch}, varying $\mu$ changes the generator
by a small bounded perturbation on each fixed $X^j$ and on $\XX$.
For $\mu$ near $\mu_c$ take a common rectangular Riesz contour with
left edge at $\re\zeta=\varkappa$ and the three other edges outside the
disk from Corollary~\ref{co:hf} for $\delta=\varkappa$. Its projection
$\Pi_\mu$ selects all roots with $\re\lambda>\varkappa$, is locally norm
continuous on each space and has constant rank.

\begin{lem}\label{le:outer}
After shrinking this neighborhood, there are $\varkappa<\varkappa'<\theta$
and a uniform constant such that
\[
 \|S_\mu(t)(I-\Pi_\mu)\|_{\XX\to\XX}\le C e^{\varkappa't},\ t\ge0 .
\]
\end{lem}
\begin{proof}
On $(I-\Pi_{\mu_c})\XX$ let $T$ be the restriction of $S_{\mu_c}(1)$.
These restrictions exist since the group commutes with the resolvent
and hence with $\Pi_{\mu_c}$. Use the equivalent Hilbert norm given
by the background energy, writing $H(y)$ for $H(Z_*y)$ in physical
variables. For any bounded weakly null sequence $y_n$ in the complement,
\[
 H(Ty_n)^2-H(y_n)^2\longrightarrow0 .
\]
On the generator domain $(u,v)\in H^1\times H^{3/2}$ and $(u_t,v_t)\in\EE$. Thus $H^{1/2},H^{-1/2}$ duality justifies the differentiated pairings. Integrate \eqref{eq:energy} there with fixed coefficients and pass to general data by density. At each fixed time the
group images are weakly null, so their second good components tend to
zero in $L^2$ by compact embedding on the fiber. Boundedness of the
group on $[0,1]$ gives the stated limit by dominated convergence.

Let $r(T)$ be the spectral radius of $T$. If $r(T)>1$, choose $\zeta\in\sigma(T)$ of modulus $r(T)$. Approaching
$\zeta$ radially from outside the spectral circle, the resolvent norm
diverges since it dominates the reciprocal distance to the spectrum.
Normalizing resolvent images of unit vectors nearly attaining the norm
gives $H(y_n)=1$ and $(T-\zeta)y_n\to0$. A weakly converging subsequence
has nonzero limit, since otherwise the preceding limit would force
$|\zeta|=1$. Its limit is an eigenvector. The eigenspace
$V=\ker(T-\zeta)$ is finite dimensional, since an orthonormal sequence
there would give the same contradiction.

The whole restricted group preserves $V$ by commutation. Its restriction
to $V$ is a matrix exponential, so every orbit in $V$ is differentiable
and $V$ lies in the generator domain. An eigenvalue $\lambda$ of that
matrix generator satisfies $e^\lambda=\zeta$ and
$\re\lambda\le\varkappa$ by the choice of the complement. Thus
$r(T)\le e^\varkappa$, which also holds if $r(T)\le1$.

On the full fiber $S_{\mu_c}(1)(I-\Pi_{\mu_c})$ is zero on the selected
cluster and equals $T$ on the complement. For $\varkappa<\varkappa'<\theta$
the spectral radius formula gives an integer $n\ge1$ with
\[
 \big\|[S_{\mu_c}(1)(I-\Pi_{\mu_c})]^n\big\|<e^{\varkappa'n}.
\]
By Lemma~\ref{le:group} and continuity of the projections this strict
bound persists near $\mu_c$. Write $t$ as a multiple of $n$ plus a
bounded remainder and use the group law to obtain the stated estimate.
Integer frequency shifts give the local charts at the endpoints.
A finite cover of the Floquet circle suffices for subsequent use.
\end{proof}

On each neighborhood in Lemma~\ref{le:outer} write $F_\mu=\operatorname{ran}\Pi_\mu$, so that $E_\theta(\mu)\subset F_\mu$. We use the upper bound
\[
 \omega_*=\max_{\mu\in\mathfrak I,\ \lambda\in\sigma(L_\mu)}\re\lambda
\]
also when only finitely many fibers occur. Indeed, the growth estimate in \sref{sec:bloch} supplies a positive lower bound for the supremum. Corollary~\ref{co:hf} then confines any maximizing sequence, after discarding finitely many terms, to a compact set of spectral parameters. Compactness of the Floquet circle and local resolvent continuity give attainment.

\begin{lem}\label{le:smooth}
The space $E_\theta$ is a closed real subspace of $X^0$. Its orthogonal projection $P$ in the physical $X^0$ norm is bounded at every fixed Sobolev order. For $j,m\ge0$ one has
\begin{equation}\label{eq:smoothing}
 \|Pw\|_{X^j}+\|PLw\|_{X^j}\le C_{j,m}\|w\|_{X^{-m}}.
\end{equation}
\end{lem}
\begin{proof}
Apply $\Pi_\mu$ to a smooth basis of the range at the center of a neighborhood. By Lemma~\ref{le:sector} and the contour formula, the resulting frame is continuous at any prescribed finite list of orders. After shrinking the neighborhood its $X^0$ Gram matrix is uniformly positive definite. Thus every fixed higher norm on $F_\mu$ is bounded by a uniform multiple of the $X^0$ norm. In this frame $L_\mu|_{F_\mu}$ is a continuous matrix.

To see measurability, for each positive integer $n$ take the spectral projection of this matrix onto the roots with $\re\lambda>\theta-1/n$ wherever the boundary line misses the spectrum. Set the projection to zero elsewhere. The first set is open and the projection is continuous there. For each fixed matrix these projections eventually coincide with the projection onto all the selected root spaces, including those on the threshold. Apply Gram--Schmidt to its columns in the physical $X^0$ inner product. At each step subtract the components along the preceding nonzero vectors and normalize the residual where its norm is positive, setting the vector equal to zero elsewhere. This gives measurable sections $e_i(\mu)$ at each of the prescribed orders. Let $P_\mu$ denote the orthogonal projection onto $E_\theta(\mu)$ in the physical $X^0$ fiber. By duality,
\[
 P_\mu f=\sum_i\ip{f}{e_i(\mu)}e_i(\mu),\ \|P_\mu\|_{X^{-m}\to X^j}\le\sum_i\|e_i(\mu)\|_{X^m}\|e_i(\mu)\|_{X^j}\le C_{j,m}.
\]
Indeed, each nonzero vector lies on the unit sphere of $F_\mu$ in $X^0$. The estimate is independent of the norms of the auxiliary spectral projections used to select the columns.

For negative orders use the dual extensions above. Density gives consistency of $P$ and $PL$ across orders. The orthogonal projections agree on overlaps and respect both the frequency shift at the endpoints and the real structure. A finite cover gives uniform bounds on the ranks and the norms above. The direct integral is an orthogonal projection with closed range in $X^0$. Applying the first bound with $m+1$ to $L:X^{-m}\to X^{-m-1}$ proves the second bound in \eqref{eq:smoothing}. On the line $P$ can have infinite rank.
\end{proof}

For $v\in E$ and $j\ge0$, \eqref{eq:smoothing} gives $\|v\|_{X^0}\le\|v\|_{X^j}=\|Pv\|_{X^j}\le C_{j,0}\|v\|_{X^0}$. Thus $E$ is closed in $X^j$ with the same topology, and the bounded projection gives a topological direct sum. Invariance gives $QLP=0$. On $X^j=E\oplus QX^j$ we have
\[
 L=\begin{pmatrix}A&B_{PQ}\\0&C\end{pmatrix},\ A=L|_E,\ B_{PQ}=PLQ,\ C=QL|_{QX^{j+1}}.
\]
Here and below, spectral calculations use complexifications. The operator $A$ is bounded on $E$ with its $X^0$ norm, and the off-diagonal block $B_{PQ}:QX^j\to E$ is smoothing but need not vanish. To estimate the exponential of $A$, use a unitary Schur triangularization in the $X^0$ norm on each fiber. Both the dimension and the matrix norm are uniformly bounded. The expansion by variation of constants about the diagonal terminates after fewer strictly upper triangular factors than the dimension. Thus for some integer $d$,
\begin{equation}\label{eq:schur}
 \|e^{-tA}\|\le C_1(1+t^d)e^{-\theta t},\ \|e^{tA}\|\le C_1(1+t^d)e^{\omega_*t},
 \ t\ge0 .
\end{equation}
These bounds pass to the direct integral without any regular choice of Jordan chains. We use $C$ for the quotient operator in operator identities and for a generic constant in estimates.

\subsection{The quotient by the growing space}\label{sec:blocks}

By \eqref{eq:smoothing}, $P,Q$ are bounded on $\XX$ and preserve the domain of its generator. Since $S(t)|_E=e^{tA}$, we have $QS(t)P=0$. Consequently
\[
 \Sq(t)=QS(t)|_{Q\XX}
\]
represents the quotient group on $Q\XX$, with inverse $\Sq(-t)$. To identify its generator, observe that $L-B_{PQ}$ is a bounded perturbation of $L$ and commutes with $P$ on the domain. Its group preserves both summands. In the variation of constants formula for this group the integral vanishes upon applying $Q$, since $QS(t-r)B_{PQ}=0$. Hence
\[
 \Sq(t)=e^{t(L-B_{PQ})}|_{Q\XX},\ \cD(C_{\XX})=Q\XX\cap Z_*^{-1}(H^1\times H^{3/2}),
 \ C_{\XX}q=QLq .
\]
On an equal-order space $QX^j$ we use the closed realization $C_j$ of $QL$ with domain $QX^{j+1}$. Closedness follows from the same block decomposition of $L-B_{PQ}$. We use the group only on the mixed space.

Write $Q_\mu=I-P_\mu$ and $S_{Q,\mu}$ for the fiber quotient group. For $Z_*w=(u,v)$ the norm on the fiber $\XX_\mu$ of $\XX$ is
\[
 \|w\|_{\XX_\mu}^2=\sum_{k\in\mathbb Z}\big(|\widehat u_k|^2+\langle k+\mu\rangle|\widehat v_k|^2\big)
\]
with Plancherel normalization. For fixed $t$, the products $Q_\mu S_\mu(t)Q_\mu$ are strongly measurable. Indeed the projections are strongly measurable, the middle factor is locally norm continuous by Lemma~\ref{le:group}, and all three factors are uniformly bounded on bounded time intervals. One can first apply the factors to simple sections and then pass to limits. It follows that
\[
 \Sq(t)Q=\int^\oplus Q_\mu S_\mu(t)Q_\mu\,d\mu .
\]

\begin{prop}\label{pr:quot}
Increasing $d$ in \eqref{eq:schur} if necessary, we have
\[
 \|\Sq(t)\|_{Q\XX\to Q\XX}\le C(1+t^d)e^{\theta t}
          \le C_\beta e^{\beta t},\ t\ge0,\ \beta>\theta .
\]
For each fixed fiber there exist $c(\mu)>0$ and $\beta_\mu<\theta$ such that
\[
 \|S_{Q,\mu}(t)\|\le c(\mu) e^{\beta_\mu t}\ (t\ge0).
\]
The first bound is uniform in the fiber. In the second, both $c(\mu)$ and the gap $\theta-\beta_\mu$ may depend on $\mu$.

On every compact subset of $\{\re\zeta>\theta\}$ the resolvent $(\zeta-C_j)^{-1}$ is uniformly bounded from $QX^j$ to $QX^{j+1}$. For large parameters in each fixed right sector it satisfies both estimates of Lemma~\ref{le:sector}. The analogous assertions hold for $L$ on the full space with the compact subset taken in $\{\re\zeta>\omega_*\}$.
\end{prop}
\begin{proof}
Work on a single fiber and suppress its index. For $H_0=X^j$ or $\XX$ put $W=(I-\Pi)H_0$ and $D_0=F\cap E^{\perp_{X^0}}$. Define
\[
 \mathcal U q=(Q\Pi q,(I-\Pi)q),\ \mathcal U^{-1}(d,w)=d+Qw
\]
between $QH_0$ and $D_0\oplus W$. Since $E\subset F$, we have $\Pi P=P$, hence $(I-\Pi)Q=I-\Pi$ and $Q\Pi Q=Q\Pi$. For $q\in QH_0$, $d\in D_0$ and $w\in W$ this gives
\[
 \begin{aligned}
 &Q\Pi q+Q(I-\Pi)q=q,\\
 &Q\Pi(d+Qw)=d+Q\Pi w=d,\\
 &(I-\Pi)(d+Qw)=(I-\Pi)w=w .
 \end{aligned}
\]
The local contour bounds and \eqref{eq:smoothing} bound both maps uniformly. Since $P$ and $\Pi$ preserve the domain, $\mathcal U$ maps $Q\cD(L)$ onto $D_0\oplus(W\cap\cD(L))$. For $w\in W\cap\cD(L)$, commutation of $\Pi$ with $L$ gives $Lw\in W$ and $Ld\in F$. In particular $QLd\in D_0$. Using $QLP=0$ we find
\[
 C(d+Qw)=QLd+QLw,\ \mathcal U C(d+Qw)=(QLd,Lw).
\]
This calculation uses only $\Pi P=P$ and requires no commutation of the two projections. Thus
\[
 \mathcal U C\mathcal U^{-1}=(QL|_{D_0})\oplus(L|_W).
\]
The first block represents $F/E$. Its spectrum consists of the remaining eigenvalues in $F$, since each selected root space is included in full. Their real parts are strictly less than $\theta$. Schur triangularization as in \eqref{eq:schur} bounds this block uniformly on the mixed space. Lemma~\ref{le:outer} on the other block and a finite cover give the first bound. On a fixed fiber choose $\beta_\mu<\theta$ above both the remaining real parts in $F$ and the exponent $\varkappa'$ of Lemma~\ref{le:outer}. The exponential absorbs the polynomial, giving the second bound even if the first block is absent.

For a compact set $\Gamma\subset\{\re\zeta\ge a\}$ with $a>\theta$, use the same splitting at orders $j$ and $j+1$. The $W$ block has no spectrum in $\Gamma$ by Lemma~\ref{le:sector} and the choice of $\Pi$. To fix both its base space and its domain locally, use the map
\[
 \Pi_\mu \Pi_{\mu_c}+(I-\Pi_\mu)(I-\Pi_{\mu_c}),
\]
which is close to the identity at both orders. In these coordinates the operators from the domain to the base space are jointly continuous in $(\mu,\zeta)$. Continuity of inversion and compactness give a uniform bound for the inverse from order $j$ to order $j+1$. For the finite quotient block use an $X^0$ orthonormal basis. The dimension and matrix norm are bounded, and each factor in the modulus of the characteristic determinant is at least $a-\theta$. The adjugate formula and equivalence of the norms on $F$ give the desired estimate. Applying measurable Gram--Schmidt to $Q\Pi$ on the local frame gives measurable bases on the sets of constant rank. Conjugating the two inverses back by $\mathcal U$ thus gives a measurable family of two-sided inverses with a bounded direct integral.

For large $|\zeta|$ in a fixed right sector, $\zeta$ also avoids $\sigma(A)$. The triangular decomposition yields
\[
 (\zeta-C_j)^{-1}=Q(\zeta-L)^{-1}|_{QX^j},
\]
so both sector estimates follow. For the full operator let $\Gamma$ be compact in $\{\re\zeta>\omega_*\}$. For every $(\mu,\zeta)\in\mathfrak I\times\Gamma$, the map $\zeta-L_\mu:X^{j+1}_\mu\to X^j_\mu$ is bijective by Lemma~\ref{le:sector} and the definition of $\omega_*$. In fixed periodic coordinates it is continuous in the operator norm between these two spaces. Continuity of inversion and compactness of the product, with the integer shift at the seam, give
\[
 \sup_{(\mu,\zeta)\in\mathfrak I\times\Gamma}
 \|(\zeta-L_\mu)^{-1}\|_{X^j_\mu\to X^{j+1}_\mu}<\infty .
\]
The direct integral therefore supplies the full inverse independently of $\theta$. At common resolvent points the equal-order inverses agree on common data by domain inclusion and injectivity. Since the mixed domain embeds into $X^1$, the mixed inverse agrees with the order-zero inverse on mixed data whenever both exist.
\end{proof}

\subsection{An analytic graph over the growing space}\label{sec:X}

Set $X=X^s$ and $Y=X^{s-1}$. We work on the complexifications of these spaces and of $E$. Write $K_g(z)=z+h(z)$ with $Ph=0$. By the block decomposition the equations for the motion on the graph and for the graph itself are
\begin{equation}\label{eq:graph}
 \begin{aligned}
 &\dot z=Az+g_h(z),\ g_h(z)=B_{PQ}h(z)+P\NN(z+h(z)),\\
 &\HH_C h=Q\NN(z+h)-Dh\,g_h,\ \HH_C h(z)=Dh(z)Az-Ch(z).
\end{aligned}
\end{equation}
We seek $h$ vanishing to second order, so both terms in $g_h$ start at degree two. If $E=0$, take the zero graph. The converse in \sref{sec:converse} includes this case. In the construction we assume $E\ne0$ and allow it to be infinite dimensional.

Write $\mathscrB_k(V)=\mathcal L^k_{\rm sym}(E,V)$ for the bounded symmetric complex $k$-linear maps. On this space $\cD_{k,V}$ sums the insertions of $A$ in the input slots. We write $\iota:V\hookrightarrow W$ for inclusion in either of the two realizations
\[
 (D,V,W)=(C_{s-1},QX,QY)\ \text{or}\ (L,X,Y).
\]
In both cases $D$ is closed on $W$ with domain $V$ and bounded from $V$ to $W$. Suppressing left composition on the output, put
\[
 \HH_{D,k}=\iota\cD_{k,V}-D:\mathscrB_k(V)\longrightarrow\mathscrB_k(W).
\]

\begin{lem}\label{le:homX}
Fix $\theta/2<b<a<\theta$. In a single equivalent norm on $E$, $\HH_{D,k}$ has a two-sided inverse $T_k$ for every $k\ge2$ in the quotient case and for every $k\ge2$ with $kb>\omega_*$ in the full space. For fixed $a,b$ there is a constant $C_1$ independent of these degrees such that
\[
 \|T_k\|_{\mathscrB_k(W)\to\mathscrB_k(V)}\le C_1,\ \|T_k\|_{\mathscrB_k(V)\to\mathscrB_k(V)}\le C_1/k .
\]
\end{lem}
\begin{proof}
We suppress the output subscript on $\cD_k$. By \eqref{eq:schur} the norm
\[
 |z|=\sup_{t\ge0}e^{at}\|e^{-tA}z\|_{X^0}
\]
is equivalent to the original one and gives $\|e^{-tA}\|'\le e^{-at}$. In this norm $M=\|A\|'\ge a$ since $1\le\|e^{tA}\|'\|e^{-tA}\|'\le e^{(M-a)t}$. For either output space,
\[
 \|\cD_k\|\le kM,\ (e^{-t\cD_k}p)(z_1,\ldots,z_k)=p(e^{-tA}z_1,\ldots,e^{-tA}z_k).
\]
In particular $\|e^{-t\cD_k}\|\le e^{-kat}$. Let $\Gamma_k$ be the positively oriented boundary of the rectangle with real interval $[kb,k(M+1)]$ and imaginary interval $[-k(M+1),k(M+1)]$. On and to the left of its left edge use
\[
 (\zeta-\cD_k)^{-1}=-\int_0^\infty e^{t\zeta}e^{-t\cD_k}\,dt .
\]
On the other three edges use the Neumann series. Thus the rectangle encloses the input spectrum and its boundary resolvent is $O(1/k)$. The closed rectangle lies in the resolvent set of $D$ by Proposition~\ref{pr:quot}, since $kb>\theta$ on the quotient and $kb>\omega_*$ in the full-space case under consideration. For $U=V,W$ write $R_U=(\zeta-\cD_{k,U})^{-1}$ and set $B_\zeta=(\zeta\iota-D)^{-1}:W\to V$. Define
\[
 T_k f=\frac1{2\pi i}\int_{\Gamma_k}B_\zeta R_W f\,d\zeta .
\]
Postcomposition by a bounded operator intertwines the input resolvents. Applying this to $\iota,D$ and $B_\zeta$ gives
\[
 \HH_{D,k} B_\zeta R_W= R_W-\iota B_\zeta\ \text{on }\mathscrB_k(W),\ B_\zeta R_W\HH_{D,k}= R_V-B_\zeta\iota\ \text{on }\mathscrB_k(V).
\]
Integrating in operator norm proves both inverse identities. Indeed $B_\zeta$ is holomorphic across the closed rectangle and the normalized integral of each $R_U$ is the identity.

The contours have length $O(k)$ and lie in a common right sector. By Proposition~\ref{pr:quot}, $\|B_\zeta\|_{W\to V}=O(1)$ and $\|B_\zeta\iota\|_{V\to V}=O(1/k)$, using the sector bounds for large $k$ and compactness for the remaining contours. Together with $R_W\iota=\iota R_V$ and the input estimate this proves both bounds.
\end{proof}

\step{Convergence at a fixed radius.}
For a series $p(z)=\sum_{k\ge0}p_k[z^k]$, use the Banach space of coefficients with finite norm
\[
 \|p\|_{\rho_*,W}=\sum_{k\ge0}\|p_k\|_{\mathcal L^k_{\rm sym}(E,W)}\rho_*^k .
\]
Here $p_k$ includes the Taylor factor $1/k!$. In compositions we average over permutations of ordered inputs, so symmetrization has norm at most one. In the quotient case let $T$ act by the inverses of Lemma~\ref{le:homX} in degrees $k\ge2$.

\begin{prop}\label{pr:X}
The graph equation \eqref{eq:graph} has a unique analytic solution germ $h:E\to QX$ with $h(0)=Dh(0)=0$. The map $K_g$ is a real-analytic embedding satisfying $F(K_g)=DK_g\,PF(K_g)$.
\end{prop}
\begin{proof}
Let $h,f,\Psi$ start in degree two with values in $QX,E,QY$, respectively. In derivatives $h_j$ denotes the polynomial $z\mapsto h_j[z^j]$. The term $Dh_j f_\ell$ has degree $k=j+\ell-1$ and multilinear norm at most $j\|h_j\|\|f_\ell\|$. As $j/k\le1$, Lemma~\ref{le:homX} gives
\[
 \|T\Psi\|_{\rho_*,QX}\le C\|\Psi\|_{\rho_*,QY},\ \|T(Dh\,f)\|_{\rho_*,QX}\le C\rho_*^{-1}\|h\|_{\rho_*,QX}\|f\|_{\rho_*,E}.
\]
We form each coefficient before applying the inverse. This requires no summability of the coefficients of $Dh$ at radius $\rho_*$.

Local complexification in \eqref{eq:map}, Cauchy's estimate and polarization give $\NN(x)=\sum_{j\ge2}N_j[x^j]$ with $\|N_j\|_{\mathcal L^j_{\rm sym}(X,Y)}\le C_1 C_2^j$. Fix $K_*\ge1$ and take $\rho_*$ small with $K_*\rho_*\le1$. On the closed ball $\|h\|_{\rho_*,QX}\le K_*\rho_*^2$ of series starting in degree two, the inclusion $E\hookrightarrow X$, coefficient convolution and \eqref{eq:smoothing} give
\[
 \begin{aligned}
 &\|\NN(z+h)\|_{\rho_*,Y}\le C_3\rho_*^2,\ \|\NN(z+h)-\NN(z+\wt h)\|_{\rho_*,Y}\le C_4\rho_*\|h-\wt h\|_{\rho_*,QX},\\
 &\|g_h\|_{\rho_*,E}\le C_5(1+K_*)\rho_*^2,\ \|g_h-g_{\wt h}\|_{\rho_*,E}\le C_6\|h-\wt h\|_{\rho_*,QX}.
\end{aligned}
\]
Here the constants are independent of $K_*,\rho_*$ under the stated restrictions. The last estimate includes the bounded linear term $B_{PQ}(h-\wt h)$. Apply $T$ to the right-hand side of the graph equation and denote the resulting map by $\cT$. In the difference of the derivative terms use
$D(h-\wt h)g_h+D\wt h(g_h-g_{\wt h})$. By the preceding estimates,
\[
 \|\cT h\|_{\rho_*,QX}\le C_7\rho_*^2+C_8 K_*(1+K_*)\rho_*^3,\ \operatorname{Lip}(\cT)\le C_9(1+K_*)\rho_* .
\]
Choose $K_*>2C_7$ first and then decrease $\rho_*$. The contraction theorem yields a fixed point. Termwise differentiation on a smaller ball proves \eqref{eq:graph} in $Y$.

For two analytic solutions with first difference $p$ in degree $k\ge2$, their nonlinear remainders $\NN(z+h)$ differ only from degree $k+1$ on, since $D\NN(0)=0$. The difference of the $g_h$ may already have the term $B_{PQ}p$ in degree $k$. In $Dh\,g_h$, however, this difference is multiplied by a derivative starting in degree one, while the difference of derivatives starts in degree $k-1$ and multiplies a term of degree at least two. Thus the degree-$k$ equation for $p$ is $\HH_{C,k}p=0$, contrary to Lemma~\ref{le:homX}. Conjugating the graph gives another solution and hence the same germ. Its real restriction is an embedding since $PK_g=\id$. Combining the two equations in \eqref{eq:graph} gives $F(K_g)=DK_g\,PF(K_g)$ in $Y$.
\end{proof}

\step{Tangency and local trajectories.}
Work now in the real spaces, in perturbation coordinates. On a $C^1$ submanifold through zero tangent to $E$, the derivative of the restriction of $P$ at zero is the identity on $E$. The inverse function theorem gives a local chart
\[
 k(z)=z+\wt h(z),\ P\wt h=0,\ \wt h(0)=D\wt h(0)=0 .
\]
For each sufficiently small $z$, suppose there is a classical solution $w$ in this chart with $w(0)=k(z)$. By \eqref{eq:smoothing}, $P:Y\to E$ is bounded, so $z(t)=Pw(t)$ is $C^1$ into $E$. Since $w(t)=k(z(t))$, it is then $C^1$ into $X$. Differentiating at zero and comparing in $Y$ gives
\[
 F(k(z))=w'(0)=Dk(z)z'(0)=Dk(z)PF(k(z)).
\]
A one-sided trajectory suffices for this calculation. Applying $Q$ yields
\[
 C\wt h(z)+Q\NN(k(z))
 =D\wt h(z)\big(Az+B_{PQ}\wt h(z)+P\NN(k(z))\big),
\]
which is \eqref{eq:graph} for $\wt h$.

Conversely, the tangency identity makes $k(z(t))$ a classical solution whenever $\dot z=PF(k(z))$. The latter vector field is $C^1$ on an open subset of $E$ by \eqref{eq:map} and \eqref{eq:smoothing}, so it has a local solution in both time directions through every nearby parameter. By Lemma~\ref{le:pair}, any small classical solution meeting the graph agrees locally with this lifted solution. While the solution remains in the chart, the times at which it lies on the graph form an open set by this argument and a relatively closed set by continuity of $w-k(Pw)$. This proves local invariance without any existence assumption for data off the graph. For an analytic chart the preceding coefficient argument now gives $k=K_g$ as germs.

\step{Compatibility across Sobolev orders.}
Fix integers $s'>s\ge12$ and the same domain, wave and threshold, with the hypotheses satisfied at both orders. The projection is defined in $X^0$ and the two realizations of $F$ agree on $X^{s'}$ by uniqueness of the harmonic extension. The higher-order graph therefore solves \eqref{eq:graph} in $X^{s-1}$. Proposition~\ref{pr:X} gives $h^{(s')}=h^{(s)}$ near zero. The common neighborhood may depend on $s'$.

\subsection{Full-space parameterization and internal resonances}\label{sec:Z}

We now construct a parameterization directly from Lemma~\ref{le:homX}. Put $d_0=\lfloor\omega_*/\theta\rfloor$. We seek an embedding $K$ and a polynomial vector field $R_{\rm int}$ on $E$ satisfying
\begin{equation}\label{eq:parametrization}
 DK(z)R_{\rm int}(z)=LK(z)+\NN(K(z)),\ K=z+\sum_{k\ge2}K_k,\ R_{\rm int}=Az+\sum_{k=2}^{d_0}r_k .
\end{equation}
If $E=0$ the construction is trivial. Otherwise $d_0\ge1$. Write $r_k$ for the homogeneous terms of the internal nonlinearity, evaluated on the diagonal. Choose
\[
 \max\{\theta/2,\omega_* /(d_0+1)\}<b<a<\theta .
\]
This is possible since $(d_0+1)\theta>\omega_*$. We use the quotient inverse through degree $d_0$ and the full inverse thereafter, since $kb\ge(d_0+1)b>\omega_*$ for $k>d_0$.

\begin{prop}\label{pr:Z}
There exist a real-analytic embedding $K$ and a polynomial vector field $R_{\rm int}$ of degree at most $d_0$ satisfying \eqref{eq:parametrization}, with $PK_j=0$ for $2\le j\le d_0$. If $d_0=1$, the dynamics on the image are analytically linearizable.
\end{prop}
\begin{proof}
Suppressing the inclusion of $E$ into $X$, the degree-$k$ equation for $k\ge2$ reads
\[
 \HH_{L,k}K_k+r_k=S_k,\ S_k=[\NN(K)]_k-\sum_{\substack{j+\ell=k+1\\j,\ell\ge2}}DK_j r_\ell .
\]
Only lower degrees enter $S_k$. For $2\le k\le d_0$ take
\[
 PK_k=0,\ QK_k=\HH_{C,k}^{-1} Q S_k,\ r_k=P S_k+B_{PQ} QK_k .
\]
The last term is forced by $P\HH_{L,k}K_k=-B_{PQ}QK_k$. Retaining all these internal terms avoids division by small spectral differences within $E$. For $k>d_0$ set $r_k=0$ and $K_k=\HH_{L,k}^{-1}S_k$. Lemma~\ref{le:homX} justifies every inversion.

Use the input norm of Lemma~\ref{le:homX} and write $u_j=\|K_j\|_{\mathscrB_j(X)}$, $\alpha_\ell=\|r_\ell\|_{\mathscrB_\ell(E)}$, where $K_1$ is the inclusion. Let $M(x)=\sum_{j\ge2}\|N_j\|x^j$, analytic at zero by \eqref{eq:map}, and set $u(t)=\sum_{j\ge1}u_jt^j$ formally. For $k>d_0$,
\[
 u_k\le C[t^k]\{M(u(t))+r(t)u(t)\},\ r(t)=\sum_{\ell=2}^{d_0}\alpha_\ell t^{\ell-1}.
\]
The first term uses the gain of a derivative. The second uses the same-order estimate and $j/(j+\ell-1)\le1$. Averaging over permutations does not increase the norm. With $P_0(t)=\sum_{j=1}^{d_0}u_jt^j$, solve
\[
 U=P_0(t)+C\{M(U)+r(t)U\}.
\]
Since $M(0)=M'(0)=r(0)=0$, the implicit function theorem gives an analytic solution with $U(0)=0$. Its coefficients are nonnegative by recursion and dominate $u_j$ by induction. Thus $K$ converges and can be differentiated termwise on a smaller ball. This proves \eqref{eq:parametrization} in $Y$. The recursion respects conjugation.

Since $\varphi=PK$ has derivative $\id$ at zero, it has a local analytic inverse, and $K$ is an embedding. Along any local solution of $\dot z=R_{\rm int}(z)$ the perturbation $w=K(z)$ solves \eqref{eq:water} about $U_*$. When $d_0=1$ the internal equation is linear.
\end{proof}

\Needspace{6\baselineskip}

\begin{cor}\label{co:XZ}
The two parameterizations satisfy $K=K_g\circ(PK)$ as germs, and $PK$ conjugates their internal vector fields.
\end{cor}
\begin{proof}
The $P$ component of \eqref{eq:parametrization} pushes $R_{\rm int}$ forward under $\varphi=PK$ to the first equation of \eqref{eq:graph} with $\wt h=QK\circ\varphi^{-1}$. The $Q$ component and the chain rule give the second equation. Uniqueness in Proposition~\ref{pr:X} gives $\wt h=h$.
\end{proof}

The supplement derives the inverse using local spectral projections, verifies the change of coordinates through degree three and gives a Fourier inversion formula when $A$ is a normal multiplication operator.

\Needspace{10\baselineskip}
\section{Exponential convergence and the geometry of the manifolds}\label{sec:converse}

We first follow the solutions on the graph into the past. For the converse, compare a given solution with the graph point that has the same projection. The difference obeys a transverse equation. We prove in two ways that the rate condition forces this difference to vanish.

\subsection{Solutions on the negative half-line}\label{sec:dyn}

\begin{prop}\label{pr:orbit}
Both parameterizations yield solutions on the entire negative half-line for all initial parameters in a fixed small ball. The same ball works for every rate in \eqref{eq:rate}. Reflection and time reversal give the stable manifold.
\end{prop}
\begin{proof}
Both internal equations have the form $\dot z=Az+g(z)$ with $g$ analytic and quadratic at zero. Fix $\theta/2<r_0<r_1<\theta$. By \eqref{eq:schur}, $\|e^{-\tau A}\|\le C e^{-r_1\tau}$. On a small ball take $C\operatorname{Lip}(g)<r_1-r_0$. Backward variation of constants and Gronwall's inequality give $\|z(-\tau)\|\le C e^{-r_0\tau}\|z(0)\|$ while the solution stays in this ball. Shrinking the initial ball keeps the solution strictly inside for all backward times, by the uniform local existence time for a bounded Lipschitz vector field there.

Returning to \eqref{eq:schur}, the nonlinear contribution is bounded by $C\|z(0)\|^2$ times
\[
 \int_0^\tau(1+(\tau-\sigma)^d)e^{-\theta(\tau-\sigma)}e^{-2r_0\sigma}\,d\sigma
 \le \frac{(1+\tau^d)e^{-\theta\tau}}{2r_0-\theta}.
\]
Thus
\[
 \|z(-\tau)\|\le C'(1+\tau^d)e^{-\theta\tau}\|z(0)\|,\ \tau\ge0 .
\]
The argument also holds on a small complex parameter ball. On real data the analytic maps and \eqref{eq:graph} or \eqref{eq:parametrization} lift the orbits to water waves satisfying all the bounds in \eqref{eq:rate}. Forward trajectories remain on the manifold as long as the local coordinates apply.

To specify a neighborhood for the converse, suppose first that $E\ne0$. Use the norm of Lemma~\ref{le:homX} with $a>\theta/2$ and put
\[
 \mathcal U_\delta=\{w:|Pw|<\delta,\ \|Qw\|_{X^s}<\delta\}.
\]
For small $\delta$, $\|h(z)\|_{X^s}\le C|z|^2$ and $\operatorname{Lip}(g_h)<a-\theta/2$ for $|z|<\delta$. Backward variation of constants now gives $|z(-\tau)|\le e^{-\theta\tau/2}|z(0)|$. Hence the part of the graph in $\mathcal U_\delta$ stays there throughout its past. When $E=0$, the zero graph has this property in every sufficiently small neighborhood.

Finally $\RR U_*=U_*$ and $\FF\RR=-\RR\FF$ by substitution. Thus $\RR w(-t)$ gives the stable trajectories with tangent space corresponding to $\re\lambda\le-\theta$.
\end{proof}

\subsection{The transverse equation}\label{sec:trans}

Let $w$ be a small classical solution and write $\rho(t)=\|w(t)\|_{X^s}$. For fixed $\theta>0$ put
\[
 z=Pw,\ b=(b_1,b_2)=K_g(z),\ d=w-b=(u,k),\ v=k-B_bu,\ H(t)=\sqrt{\B_t(u,v)} .
\]
Here $V_b,B_b$ denote the velocity components at $U_*+b$. The reference point $b$ lies on the graph at each time but need not follow the internal dynamics. We have $Pd=0$. Set $\Delta=\NN(w)-\NN(b)$ and $r_0=F(w)-F(b)-DF(b)d$. The transverse equation has two forms,
\begin{equation}\label{eq:transverse}
 \begin{aligned}
 &d_t=Cd+f_0,\ f_0=Q\Delta-Dh(z)(B_{PQ}d+P\Delta),\\
 &d_t=DF(b)d+r,\ r=r_0-DK_g(z)(B_{PQ}d+P\Delta).
\end{aligned}
\end{equation}
Indeed,
\[
 b_t=DK_g(z)PF(w),\ F(b)=DK_g(z)PF(b),\ P(F(w)-F(b))=B_{PQ}d+P\Delta .
\]
Thus $Pb_t=Pw_t$ along the reference curve, although $PF(b)$ and $PF(w)$ need not agree. The first equation in \eqref{eq:transverse} will be used in a weak norm and the second in the moving energy. Since $DK_g$ contains the inclusion of $E$, the second equation requires separate control of $B_{PQ}d$.

\begin{lem}\label{le:trans}
In a sufficiently small fixed neighborhood,
\begin{equation}\label{eq:control}
 \|f_0\|_{X^{-1}}\lesssim\rho(t)H,\ |(H^2)'|\lesssim\rho(t)H^2+H(\|v\|_2+\|d\|_{X^{-2}}).
\end{equation}
In particular $|(H^2)'|\le C H^2$.
\end{lem}
\begin{proof}
By \eqref{eq:map} at $j=s,s-1$, $w_{tt}=DF(w)w_t$ in $X^{s-2}$, and $w_t,w_{tt}$ are $O(\rho(t))$ in $X^{s-1},X^{s-2}$, respectively. By \eqref{eq:smoothing}, $z_t=Pw_t$ and $z_{tt}=Pw_{tt}$ are $O(\rho(t))$ in $E$. Using
\[
 b_t=DK_g(z)z_t,\ b_{tt}=D^2K_g(z)[z_t,z_t]+DK_g(z)z_{tt}
\]
gives the same bound for $b,b_t,b_{tt}$ in $X^s$. By Lemma~\ref{le:good}, the second equation of \eqref{eq:transverse} has the form \eqref{eq:moving} with
\[
 a=c-V_b,\ q=1-a\dd_x B_b+\dd_t B_b,\ R=R_{\eta_*+b_1},\ (f,g)=Z_{U_*+b}r .
\]
The sign of $\dd_tB_b$ follows from $v_t=k_t-B_bu_t-(\dd_tB_b)u$. The coefficient formulas and \eqref{eq:map} bound $B_b-B_*,V_b-V_*$ and their first two time derivatives by $C\rho(t)$ in $H^{s-1}$. In particular $q_t=-a_t\dd_xB_b-a\dd_x\dd_t B_b+\dd_t^2 B_b$, so $\xi\lesssim\rho(t)$. By Lemma~\ref{le:kernel}, $\|R\|_{2\to2}$ is uniformly bounded. We can therefore fix a single $C_0$ in Lemma~\ref{le:energy} throughout the neighborhood. The regularity of classical solutions suffices for the pairings in that lemma.

Since $k=v+B_bu$ and $B_b$ is uniformly bounded in $L^\infty$, the energy equivalence in Lemma~\ref{le:energy} gives
\[
 \|v\|_2+\|d\|_{X^{-2}}\le \|v\|_2+\|d\|_{X^0}
 \lesssim \|u\|_2+\|v\|_2\lesssim H .
\]
The constants are uniform in time while $w$ stays in the fixed neighborhood. Also $\|d\|_{X^s}\lesssim\rho(t)$. By \eqref{eq:map} at $j=3$, $F:X^3\to X^2$ is analytic. Continuity of $D^2F$ at zero gives a uniform bound on a small ball containing the segment from $b$ to $w$. Taylor's formula and interpolation yield
\[
 r_0=\int_0^1(1-\sigma)D^2F(b+\sigma d)[d,d]\,d\sigma,\ \|r_0\|_{X^2}\lesssim\|d\|_{X^3}^2 \le\|d\|_{X^0}\|d\|_{X^6}\lesssim\rho(t)H .
\]
For the term linear in $d$ write $G_b=G(\eta_*+b_1)$, $G_*=G(\eta_*)$ and set
$J_b=G_bv-(\dd_xV_b)u$. Let $J_*$ denote the same expression at $b=0$ with $d$ fixed, and put $\delta J=J_b-J_*$. Subtracting the formulas for $D\FF$ at the two states in Lemma~\ref{le:good} gives
\[
 \begin{aligned}
 &\delta J=(G_b-G_*)v-G_*[(B_b-B_*)u]-\dd_x(V_b-V_*)u,\\
 &(DF(b)-L)d=\binom{-(V_b-V_*)u_x+\delta J} {-(V_b-V_*)k_x+(B_b-B_*)J_*+B_b\,\delta J}.
\end{aligned}
\]
Here $\dd_x(V_b-V_*)$ differentiates only the coefficient. By Lemma~\ref{le:kernel}, $G_b-G_*$ is $O(\rho)$ on $L^2$ and $G_*:L^2\to H^{-1}$ is bounded. The differences of $B,V$ are $O(\rho)$ in $W^{2,\infty}$. Since $W^{1,\infty}$ acts on $H^{-1}$ by duality, both rows are $O(\rho H)$ in $H^{-1}$. Thus $\Delta=(DF(b)-L)d+r_0$ satisfies $\|\Delta\|_{X^{-1}}\lesssim\rho H$.

Since $Qd=d$, we have $B_{PQ}d=PLd$, which need not vanish. Both $P$ and $L$ are fixed independently of $b$. Apply \eqref{eq:smoothing} with $(j,m)=(s,1)$ to $\Delta$ and with $(j,m)=(s,2)$ to $d$ to obtain
\[
 \|P\Delta\|_{X^s}\lesssim\rho H,\ \|B_{PQ}d\|_{X^s}\lesssim\|d\|_{X^{-2}}\lesssim H .
\]
Use $\|Dh(z)\|\lesssim\rho$ in the first equation of \eqref{eq:transverse} and boundedness of $DK_g$ in the second. This gives the asserted bound on $f_0$ and
$\|r\|_{X^2}\lesssim\rho H+\|d\|_{X^{-2}}$. Since $(f,g)=(r_1,r_2-B_b r_1)$ for $r=(r_1,r_2)$, we have $\|f\|_2+\|g\|_{H^{1/2}}\lesssim\|r\|_{X^2}$. Thus \eqref{eq:energy} gives \eqref{eq:control}, and the energy comparison above yields $|(H^2)'|\le CH^2$.
\end{proof}

\begin{cor}\label{co:unique}
A given solution meeting the graph agrees with the graph trajectory through that point throughout their common interval in the neighborhood.
\end{cor}
\begin{proof}
The transverse energy vanishes at the meeting time. Applying the coarse bound in both time directions gives $d=0$ throughout the interval. The projection $Pw$ then solves the analytic internal equation, for which uniqueness holds in $E$.
\end{proof}

\step{Regularization by the quotient resolvent.}
We give two proofs of the converse in Theorem~\ref{ma:all}. Both use Lemma~\ref{le:trans} and the following regularization. Choose $\Lambda_0$ larger than $\omega_*,\theta$ and a growth bound for the mixed group. Set $\mathsf R_j=(\Lambda_0-C_j)^{-1}$ and $\mathsf R_{\XX}=(\Lambda_0-C_{\XX})^{-1}$. We omit the subscript on common data. By Proposition~\ref{pr:quot},
\begin{equation}\label{eq:negative}
 D_1=\mathsf R^2d,\ \|d\|_{X^{-2}}\lesssim\|D_1\|_{\XX}\lesssim H,\ \|\mathsf R^2 f_0\|_{\XX}\lesssim\|f_0\|_{X^{-1}}.
\end{equation}
Indeed, the mixed inverse agrees with $\mathsf R_0$ on $Q\XX$, and the equal-order inverses agree by injectivity at the lower order. In particular
\[
 \mathsf R^2f_0=\mathsf R_0\mathsf R_{-1}f_0\in QX^1\hookrightarrow Q\XX,\ d=(\Lambda_0-C_{-2})(\Lambda_0-C_{-1})D_1 .
\]
The last identity uses $D_1\in Q\XX\hookrightarrow QX^0$ and each factor loses one derivative. The upper bound on $D_1$ follows from $\|d\|_{X^0}\lesssim H$. One inverse would be insufficient on general $X^{-1}$ data. For $g\in L^2\setminus H^{1/2}$ the vector $h=Q(0,g)$ still lies outside $\XX$ by \eqref{eq:smoothing}. Taking $f=(\Lambda_0-C_{-1})h$ gives $\mathsf R_{-1}f=h$.

For the actual difference $d\in C(X^s)\cap C^1(X^{s-1})$, both $d$ and $D_1$ lie in the mixed generator domain. Commuting the resolvent with the generator on that domain yields
\[
 D_1'=C_{\XX}D_1+\mathsf R^2 f_0 .
\]
The additional factor $\rho(t)$ in \eqref{eq:control} makes the forcing decay faster than the original orbit.

\subsection{The converse by elimination on each fiber}\label{sec:Yone}

We use the uniform bound of Proposition~\ref{pr:quot} with one $\beta>\theta$ to subtract a particular solution. For the homogeneous remainder we choose a rate above $\beta_\mu$ on each fiber of a common set of full measure.

Suppose \eqref{eq:rate} holds. Fix $\theta/2<r<\theta$ and $\theta<\beta<2r$. For $T<0$ put
\[
 \eta_T=\sup_{t\le T}e^{-r(t-T)}\rho(t),\ M_T=\sup_{t\le T}e^{-r(t-T)}H(t).
\]
Since $H(t)\lesssim\|d(t)\|_{X^s}\lesssim\rho(t)$, we have $M_T\le C\eta_T\le C C_r e^{rT}\to0$ as $T\to-\infty$. By Proposition~\ref{pr:quot}, \eqref{eq:control} and \eqref{eq:negative}, the following integral converges absolutely in $\XX$ for $t\le T$,
\[
 D_2(t)=\int_{-\infty}^t\Sq(t-\tau)\mathsf R^2 f_0(\tau)\,d\tau,\ \|D_2(t)\|_{\XX}\le \frac{C_\beta\eta_T M_T}{2r-\beta}e^{2r(t-T)} .
\]
Indeed the integrand is bounded by $C_\beta e^{\beta(t-\tau)}\eta_T M_T e^{2r(\tau-T)}$. Splitting the integral at a finite initial time and using the equation for $D_1$ shows that $Y_0=D_1-D_2$ is a homogeneous quotient orbit. For each $0<q'<\theta$, \eqref{eq:rate} gives $D_1(t)=O(e^{q't})$. The same holds for $D_2$ since $2r>\theta$.

Fix $T$. For each rational $q\in(0,\theta)$ choose $q<q'<\theta$. With the shifted weights $\langle j+\mu\rangle$ in the fiber norms, Tonelli's theorem and Plancherel give
\[
 \int\sum_{n\ge1}e^{2qn}\|Y_{0,\mu}(T-n)\|_{\XX_\mu}^2\,d\mu=\sum_{n\ge1}e^{2qn}\|Y_0(T-n)\|_{\XX}^2\le C_{T,q'}\sum_{n\ge1}e^{-2(q'-q)n}<\infty .
\]
Intersect the full-measure sets of convergence for all these $q$ with the full-measure sets where the fiber group identity holds for each integer $n\ge1$. This is a countable intersection by the choice of times and rates. Now fix a fiber in this set and choose a rational $\max(0,\beta_\mu)<q<\theta$ using the strict bound in Proposition~\ref{pr:quot}. Then
\[
 \|Y_{0,\mu}(T)\|\le c(\mu) e^{\beta_\mu n}\|Y_{0,\mu}(T-n)\|
 \le C_{\mu,q,T}e^{-(q-\beta_\mu)n}\longrightarrow0 .
\]
Thus $Y_0(T)=0$ and the group identity on the full space gives $Y_0=0$ on the whole tail. This argument requires fiber representatives only at countably many times.

It follows from \eqref{eq:negative} that
$\|d(t)\|_{X^{-2}}\lesssim\eta_T M_T e^{2r(t-T)}$. Since $B_b$ is bounded in $W^{2,\infty}$, $\|v\|_{H^{-2}}\lesssim\|d\|_{X^{-2}}$. Interpolation with $H^{1/2}$ gives
\[
 \|v(t)\|_2\lesssim\|d(t)\|_{X^{-2}}^{1/5}H(t)^{4/5}
 \lesssim\eta_T^{1/5}M_T e^{r(t-T)}.
\]
Here $-2/5+(1/2)(4/5)=0$ and $e^{6r(t-T)/5}\le e^{r(t-T)}$. Since $H(-\infty)=0$, integrating \eqref{eq:control} yields
\[
 H(t)^2\le C(\eta_T+\eta_T^{1/5})M_T^2
             \int_{-\infty}^t e^{2r(\tau-T)}\,d\tau .
\]
Multiplication by $e^{-2r(t-T)}$ and passage to the supremum give
$M_T^2\le C_r(\eta_T+\eta_T^{1/5})M_T^2$. Thus $M_T=0$ for $T$ sufficiently negative. The coarse estimate in Lemma~\ref{le:trans} propagates this identity to time zero.

\subsection{The converse by approximation from below}\label{sec:Ytwo}

\begin{lem}\label{le:finite}
Fix $\theta<\beta<\gamma$. If $\rho\le\delta_1$ on $[a,t]$ for sufficiently small $\delta_1$, then
\[
 H(t)\le C_\gamma e^{\gamma(t-a)}H(a)
\]
with a constant independent of the initial time and the length of the interval.
\end{lem}
\begin{proof}
Set $A_0=H(a)$ and $M_0=\max_{a\le s'\le t}e^{-\gamma(s'-a)}H(s')$. Variation of constants in the equation for $D_1$, with Proposition~\ref{pr:quot} and \eqref{eq:negative}, gives for $a\le s'\le t$
\[
 e^{-\gamma(s'-a)}\|d(s')\|_{X^{-2}}
 \le C\{A_0+\delta_1 M_0/(\gamma-\beta)\}=:D_0 .
\]
Interpolation as above gives $e^{-\gamma(s'-a)}\|v(s')\|_2\le C D_0^{1/5}M_0^{4/5}$. Integrate \eqref{eq:control} up to $s'$, multiply by $e^{-2\gamma(s'-a)}$ and take the maximum. The weighted time integral is bounded by $1/(2\gamma)$, so
\[
 M_0^2\le A_0^2+C_\gamma\{\delta_1 M_0^2+D_0M_0+D_0^{1/5}M_0^{9/5}\}.
\]
Young's inequality bounds the two mixed terms together by $\delta M_0^2+C_\delta D_0^2$. Choose $\delta$ small and then $\delta_1$ small for the fixed $\beta,\gamma$ to absorb the terms in $M_0^2$.
\end{proof}

Choose a strictly increasing sequence $\theta_n\to\theta^-$ with $3\theta/4\le\theta_n<\theta$ and write $E_n=E_{\theta_n}$, with orthogonal projection $P_n$. Write $K_{g,n}(z)=z+h^{[n]}(z)$ and let $H_n$ be the square root of the transverse energy with reference point $b_n=K_{g,n}(P_nw)$. The graph maps $K_{g,n}$ of \sref{sec:X} can be constructed on a common ball in the $X^0$ norm of their respective domains with a common Lipschitz bound into $X^s$. Use the zero graph whenever $E_n=0$. We detail the uniformity since the projections need not be norm continuous.

First apply Lemma~\ref{le:outer} with an auxiliary threshold $\theta/2$. The resulting finite cover and larger clusters work for every $n$, so the rank bounds, smoothing constants and polynomial degrees in \eqref{eq:smoothing}--\eqref{eq:schur} are uniform. Take $b=9\theta/16$ and $a=5\theta/8$. The gap $\theta_n-a\ge\theta/8$ makes the backward contraction norms uniformly equivalent to $X^0$ by \eqref{eq:schur}. Hence a common upper bound for $\|A\|'$ may be used in the rectangles. Their left edges lie at least $\theta/8$ to the right of every quotient spectral bound. For bounded degrees the proof of Proposition~\ref{pr:quot} gives uniform resolvent bounds using the fixed larger clusters and this separation. For large degrees use the compression formula of Proposition~\ref{pr:quot} in the common sector. Thus one can choose $K_*$ and then $\rho_*$ in the proof of Proposition~\ref{pr:X} independently of $n$. On the ball of radius $\rho_*/2$, termwise differentiation and $\sup_{k\ge2}k2^{1-k}<\infty$ give $\|Dh^{[n]}\|\le CK_*\rho_*$. Since $\sup_{k\ge2}k(k-1)2^{2-k}<\infty$, we also obtain $\|D^2h^{[n]}\|\le CK_*$ on this half-ball. Uniform norm equivalence now gives a common neighborhood for Lemma~\ref{le:trans}.

Choose a common ambient neighborhood small enough that all $P_nw$ there belong to these parameter balls. For a solution satisfying \eqref{eq:rate}, fix $n$ and choose
$\theta_n<\beta_n<\gamma_n<r_n<\theta$. On a sufficiently negative tail apply Lemma~\ref{le:finite} for the $n$th graph. Sending $a\to-\infty$ and using $H_n(a)=O(e^{r_n a})$ gives $H_n(t)=0$ on this tail. Both its endpoint and the constants in that lemma may depend on $n$. The coarse estimate and the common domain propagate membership in each graph to time zero.

Put $w'=K_g(Pw(0))$. After shrinking the initial neighborhood, Proposition~\ref{pr:orbit} puts the entire past orbit through $w'$ in the common neighborhood and gives \eqref{eq:rate}. Applying the same finite-interval argument to that orbit places $w'$ on every graph $K_{g,n}$. Consequently
\[
 \|w(0)-w'\|_{X^s}\le C\|P_n(w(0)-w')\|_{X^0}\longrightarrow0 .
\]
Indeed $\bigcap_n E_n=E_\theta$ by the fiberwise selection rule and countable intersection, and the $E_n$ decrease. For $m\ge n$ and $x\in X^0$,
\[
 \|P_nx-P_mx\|_{X^0}^2=\|P_nx\|_{X^0}^2-\|P_mx\|_{X^0}^2 .
\]
The limit thus exists, belongs to every $E_n$, and has the same pairings as $x$ against $E_\theta$. It equals $Px$. This strong convergence suffices since $Pw'=Pw(0)$. Corollary~\ref{co:unique} gives coincidence of the orbits.

\Needspace{6\baselineskip}
\begin{proof}[Proof of Theorem~\ref{ma:all}]
Lemma~\ref{le:smooth} gives the parameter space. Proposition~\ref{pr:X} constructs the analytic graph. By the tangency argument in \sref{sec:X}, each competing analytic graph with the stated trajectory property solves \eqref{eq:graph}. Its germ is therefore unique. Proposition~\ref{pr:Z} and Corollary~\ref{co:XZ} give a second parameterization. Proposition~\ref{pr:orbit} and Corollary~\ref{co:unique} yield local invariance, uniqueness of trajectories and decay.

To make the equality of germs precise, let $\mathcal A_\delta$ consist of perturbations at time zero of classical past orbits satisfying \eqref{eq:rate} and $\sup_{t\le0}\|w(t)\|_{X^s}<\delta$. Fix $\delta$ small enough for the converse in \sref{sec:Yone} or \sref{sec:Ytwo}. Thus $\mathcal A_\delta$ lies on the graph in its chart. Conversely, the proof of Proposition~\ref{pr:orbit} yields
\[
 \sup_{t\le0}\|w(t)\|_{X^s}\le C_\theta\|z\|_{X^0},
 \ w(0)=K_g(z),
\]
for all sufficiently small $z$, together with every rate in \eqref{eq:rate}. Since $z=Pw(0)$, there is a radius $\delta'>0$ with $C_\theta\delta'<\delta$ such that, writing $B_{\delta'}$ for the open $X^s$ ball about zero,
\[
 \mathcal A_\delta\cap B_{\delta'}=K_g(E_{\rm loc})\cap B_{\delta'}.
\]
Both radii are independent of $r$. If $P=0$, then $b=0$ in \eqref{eq:transverse}, and the converse forces the orbit to be zero. Reversibility gives the stable side, and \eqref{eq:bfg} gives nontriviality for the stated subharmonic periods.
\end{proof}

\begin{plainremark}
The half-orbit characterization also gives uniqueness among $C^1$ graphs with the same tangent space and the same trajectory property. On the unstable side with $E\ne0$, let $k$ be the chart of a competing graph with $Pk(z)=z$ as in \sref{sec:X}. By tangency, the reduced equation and its nonlinear part are
\[
 \dot z=Az+g(z),\ g(z)=PF(k(z))-Az,\ g(0)=Dg(0)=0 .
\]
Indeed $Dk(0)$ is the inclusion of $E$ and $PL|_E=A$. Fix $0<r<a<\theta$. By \eqref{eq:schur} an equivalent norm on $E$ is
\[
 |z|_a=\sup_{\tau\ge0}e^{a\tau}\|e^{-\tau A}z\|_{X^0},\ |e^{-tA}z|_a\le e^{-at}|z|_a\ (t\ge0).
\]
On a sufficiently small ball in this norm, $g$ is Lipschitz with constant $l<a-r$. While the backward solution stays there,
\[
 e^{at}|z(-t)|_a\le |z(0)|_a+l\int_0^t e^{au}|z(-u)|_a\,du,
 \ |z(-t)|_a\le e^{-(a-l)t}|z(0)|_a
\]
by variation of constants and Gronwall's inequality.

First set $r=\theta/2$ and fix $a\in(r,\theta)$. Choose the ball so that its image under $k$ lies in the smallness neighborhood of Theorem~\ref{ma:all}. Initial points in the concentric half-ball stay there for all backward times, by the estimate and local continuation for the Lipschitz equation. For each $\theta/2<r<\theta$, choose a new $a\in(r,\theta)$. The same trajectory eventually enters the corresponding smaller ball since it tends to zero. Applying the estimate from that time and absorbing the finite remaining interval into the constant gives \eqref{eq:rate} for $k(z(t))$, since $k$ is locally Lipschitz into $X$. Theorem~\ref{ma:all} now places $k(z)$ on the constructed graph, and $Pk(z)=z$ gives $k(z)=K_g(z)$ near zero. The case $E=0$ is immediate. Reversibility gives the stable assertion.
\end{plainremark}

\subsection{The logarithmic decay rate}\label{sec:end}

\begin{prop}\label{pr:log}
Suppose a nonstationary solution converges to the background as $t\to-\infty$. Then $-\log\|w(t)\|_{X^s}/|t|$ has a limit $\ell\in[0,\omega_*]$. If $\ell>0$, the solution lies in $W^u_\ell$ for all sufficiently negative times.
\end{prop}
\begin{proof}
The solution cannot meet the equilibrium at any finite time. Indeed its zero set is relatively closed by continuity and relatively open by Lemma~\ref{le:pair}, applied on a small time interval about any zero. The time interval is connected and the solution is nonstationary. Put
\[
 \ell=\limsup_{t\to-\infty}\frac{-\log\|w(t)\|_{X^s}}{|t|}.
\]
If $\ell>0$, choose $0<\theta<\beta<\gamma<r<\ell$. There are $a_j\to-\infty$ with $\|w(a_j)\|_{X^s}\le e^{r a_j}$. Fix $t$ so negative that Lemma~\ref{le:finite} applies on every $[a_j,t]$ with $a_j<t$. Writing $H_\theta$ for the square root of the transverse energy at threshold $\theta$, we obtain
\[
 H_\theta(t)\le C_\gamma e^{\gamma(t-a_j)} H_\theta(a_j)
       \le C'_\gamma e^{\gamma t+(r-\gamma)a_j}\longrightarrow0 .
\]
Thus $H_\theta(t)=0$ for every sufficiently negative $t$, with the endpoint of the tail allowed to depend on $\theta,\beta,\gamma,r$. If $\ell>\omega_*$, including $\ell=+\infty$, taking $\omega_*<\theta<\ell$ would give $E_\theta=0$ and hence a zero of the solution. For $0<\theta<\ell$ shift the endpoint far enough into the tail for Proposition~\ref{pr:orbit} to apply. Its half-orbit agrees with the given solution there by Lemma~\ref{le:pair}. Thus for each $0<p<\theta$, \eqref{eq:rate} gives
$-\log\|w(t)\|_{X^s}/|t|\ge p-\log(C_p)/|t|$.
Taking the lower limit as $t\to-\infty$ and then letting $p\to\theta^-$ and $\theta\to\ell^-$ proves existence of the limit. For $\ell>0$ fix a single $T<0$ so that $w$ stays within the smallness neighborhood of Theorem~\ref{ma:all} at threshold $\ell$ on $(-\infty,T]$. For each $0<p<\ell$ the bound at rate $p$ holds on some $(-\infty,T_p]$ with $T_p\le T$. Continuity extends the bound to $[T_p,T]$ with a possibly larger constant. Thus the orbit shifted to end at $T$ satisfies \eqref{eq:rate} at $\ell$, and Theorem~\ref{ma:all} puts the tail on the graph at $\ell$. If $\ell=0$, eventual nonnegativity of the quotient gives the limit directly.
\end{proof}

For $0<\theta_1<\theta_2$, a sufficiently small point of the $\theta_2$ graph generates a half-orbit that satisfies every rate below $\theta_1$. By the uniform smallness bound in the proof of Theorem~\ref{ma:all}, its entire half-orbit lies in the neighborhood for the converse at $\theta_1$. Thus $W^u_{\theta_2}\subset W^u_{\theta_1}$ as germs, and likewise on the stable side. For any sequence $\theta_n\to0^+$, an exponentially convergent orbit lies on one of these manifolds sufficiently far in the direction of convergence. No common chart radius as $\theta_n\to0^+$ is required.

\subsection{The relative Hamiltonian and isotropy}\label{sec:sympl}

On the line the periodic background can have infinite energy, and subtracting its density may leave a nonintegrable linear term. We define the relative Hamiltonian directly from the surface vector field.

Let $J_c=\left(\begin{smallmatrix}0&1\\-1&0\end{smallmatrix}\right)$ and use on $X^0\times X^0$ the real pairing $\omega(f,g)=\ip{-J_cf}{g}_{L^2}$. This constant form is continuous and weakly nondegenerate on $X^{s-1}$, as seen by taking $g=-J_cf$. On a small ball about zero in $X^{s-1}$ define
\[
 \mathfrak h(w)=\int_0^1\omega(F(\tau w),w)\,d\tau .
\]
Since \eqref{eq:map} gives $\|F(\tau w)\|_{X^{s-2}}\le C\tau\|w\|_{X^{s-1}}$, the integral converges absolutely and is $O(\|w\|_{X^{s-1}}^2)$.

\begin{prop}\label{pr:hrel}
The function $\mathfrak h$ is real-analytic and satisfies $D\mathfrak h(w)d=\omega(F(w),d)$. It is conserved along classical solutions and vanishes on both local strong manifolds in perturbation coordinates.
\end{prop}
\begin{proof}
Fix $w\in X^{s-1}$ in the ball defining $\mathfrak h$ and keep its surface $\eta$ fixed. Proposition~\ref{pr:analytic} at order $s-2$ gives the finite-energy extensions of perturbation traces and
\[
 \|G(\eta)\chi\|_{H^{s-3}}\le C\|\chi\|_{H^{s-2}} .
\]
For smooth real traces $\varphi,\chi$, compactly supported on the line or periodic on the torus, denote the pullbacks of these extensions by $\wt\varphi,\wt\chi$. Choose $\zeta\in C_c^\infty((-\infty,0])$ equal to one near zero and set
\[
 E_0\varphi(x,z)=\zeta(z)\varphi(x),\ u=\wt\varphi-E_0\varphi .
\]
Then $u|_{z=0}=0$ and $\nabla u\in L^2(\Omega)$. The Hardy cutoff and density argument in Proposition~\ref{pr:analytic} allows $u$ as a test function in the weak equation for $\wt\chi$. It gives
\[
 \begin{aligned}
 \int_\Omega\nabla\wt\varphi\cdot\mathsf A\nabla\wt\chi
 &=\int_\Omega\nabla E_0\varphi\cdot\mathsf A\nabla\wt\chi\\
 &=\int_M\varphi\,(\mathsf A\nabla\wt\chi)_2\big|_{z=0}\,dx
 =\ip{\varphi}{G(\eta)\chi}.
 \end{aligned}
\]
The second equality uses the flux trace of Proposition~\ref{pr:analytic} and the fact that the lift has bounded support in depth. The first integral is absolutely convergent and symmetric since $\mathsf A$ is symmetric. By the bound above and density in the trace variables,
\[
 \ip{\varphi}{G(\eta)\chi}=\ip{G(\eta)\varphi}{\chi},
 \ \varphi,\chi\in H^{s-2}.
\]
This suffices on the entire $X^{s-1}$ ball. For surfaces satisfying the stronger hypothesis of Lemma~\ref{le:kernel}, the pairing extends also to $H^1$ traces by that lemma.

Let $f,g\in X^{s-1}$. Since $B-B_*\in H^{s-2}$, both $Z_Uf$ and $Z_Ug$ belong to $X^{s-2}$. The shear preserves $\omega$ by cancellation of the terms containing the real multiplier $B$. By Lemma~\ref{le:good} at $j=s-1$, as a map $X^{s-2}\to X^{s-3}$ we have
\[
 -J_cZ_U D\FF(U)Z_U^{-1}
 =\begin{pmatrix}1-aB_x&-a\partial_x\\
                  \partial_x(a\,\cdot)&G(\eta)\end{pmatrix}.
\]
The off-diagonal terms pair symmetrically by integration by parts. Denote the displayed matrix by $\mathcal M_U$. All pairings below are defined in $X^0$, and compatibility of the derivatives at the two orders gives
\[
 \begin{aligned}
 \omega(DF(w)f,g)
 &=\ip{\mathcal M_U Z_Uf}{Z_Ug}_{L^2}
 =\ip{Z_Uf}{\mathcal M_U Z_Ug}_{L^2}\\
 &=\omega(DF(w)g,f).
 \end{aligned}
\]
By skew-symmetry of $\omega$,
\[
 \omega(DF(w)f,g)+\omega(f,DF(w)g)=0 .
\]
Local integration of the convergent Taylor series in \eqref{eq:map} gives real analyticity. To compute the differential, use the preceding identity at $\tau w$ to obtain
\[
 \begin{aligned}
 D\mathfrak h(w)d
 &=\int_0^1\big\{\tau\omega(DF(\tau w)d,w)+\omega(F(\tau w),d)\big\}\,d\tau\\
 &=\int_0^1\partial_\tau\big[\tau\omega(F(\tau w),d)\big]\,d\tau
 =\omega(F(w),d).
 \end{aligned}
\]
Along a classical solution $w$ the chain rule in $X^{s-1}$ gives $\frac{d}{dt}\mathfrak h(w(t))=\omega(F(w(t)),F(w(t)))=0$. Taking the limit at the convergent end of each half-orbit gives the value $\mathfrak h(0)=0$ on both manifolds.
\end{proof}

For isotropy, let $z$ solve $\dot z=Az+g_h(z)$ in the graph chart and let $\xi$ denote a variation of the initial parameter propagated along it. Fix $0<r<a<\theta$ and use the equivalent norm $|\cdot|_a$ from the remark following the proof of Theorem~\ref{ma:all} in \sref{sec:Ytwo}. On a sufficiently small ball $\|Dg_h(z)\|_a\le a-r$. The variational equation and backward variation of constants give
\[
 \dot\xi=A\xi+Dg_h(z)\xi,\ |\xi(-t)|_a\le e^{-rt}|\xi(0)|_a,\ t\ge0 .
\]
Indeed the same integral inequality as in that remark holds with $l=a-r$. Thus $f=DK_g(z)\xi$ decays in $X^s$. Differentiation of the lifted equation in $X^{s-1}$ gives $f_t=DF(w)f$. For two such variations $f_1,f_2$, the identity just proved gives
\[
 \frac{d}{dt}\omega(f_1,f_2)=0,\ \lim_{t\to-\infty}\omega(f_1(t),f_2(t))=0 .
\]
This proves isotropy on the unstable manifold. The relation $\omega(\RR f,\RR g)=-\omega(f,g)$ gives the stable case.

On the torus put $I=\int_M\psi\eta_x$. By symmetry and the shape derivative in Lemma~\ref{le:good},
\[
 D_\eta\ip{\psi}{G(\eta)\psi}[u]
 =\int_M u(V\psi_x-BG(\eta)\psi)
 =\int_M u\big(\psi_x^2-(1+\eta_x^2)B^2\big).
\]
Set $\mathcal H_c(U)=\frac12\int_M(\eta^2+\psi G(\eta)\psi)+cI(U)$ on the torus. The derivative just computed and symmetry in the trace variable give $J_c\nabla\mathcal H_c(U)=\FF(U)$. Hence $\mathfrak h(w)=\mathcal H_c(U_*+w)-\mathcal H_c(U_*)$. Since $\nabla I=(-\psi_x,\eta_x)$, translation invariance gives
\[
 \frac{d}{dt}I(U(t))
 =-\ip{J_c\nabla I}{\nabla\mathcal H_c}_{L^2}
 =-D\mathcal H_c(U)U_x=0 .
\]
Here the translation curve is differentiable in $X^{s-1}$ for $U\in X^s$. Taking limits along the orbits gives the background momentum on both manifolds. For $u=1$ the displayed shape derivative vanishes by vertical translation invariance in infinite depth.

As $G1=0$, averaging \eqref{eq:water} gives $\partial_t\av{\eta}=0$ and $\partial_t\av{\psi}=-\av{\eta}$. Convergence to the prescribed equilibrium forces both perturbation means to vanish. On the line we use only the relative Hamiltonian in the moving frame, without separating total energy and momentum.

\section{Dimension and dynamics on the principal instability band}\label{sec:peak}

At fixed amplitude, Corollary~\ref{co:hf} confines all eigenvalues above a prescribed positive growth rate to a bounded disk. To prove Theorem~\ref{ma:peak} we need an estimate uniform in the collision index as $\eps\to0$. Two cancellations in coordinates that straighten the transport reduce the problem to a fixed compact spectral window.

\subsection{The density transformation and cancellation through second order}\label{sec:density}

As in Lemma~\ref{le:sector}, put
\[
 c_0=\av{a_*^{-1}}^{-1},\ y'(x)=c_0/a_*(x),\ y(0)=0,\ \kappa=y^{-1}.
\]
Write $\kappa_{\rm cf}=\kappa_*$ for the conformal boundary coordinate. On quasiperiodic functions set $U=\kappa' u\circ\kappa$ and $V=v\circ\kappa$, where $(u,v)$ are the good unknowns. After removing the factor $e^{i\mu y}$ we retain the notation $(U,V)$ and write $\mathcal L$ for the transformed generator. With $\nu_j=j+\mu$, $\partial_\mu=\partial_y+i\mu$ and $D_\mu$ the multiplier with symbol $|\nu_j|$, the equations become
\[
 U_t=c_0\partial_\mu U+(D_\mu+R)V,\ V_t=c_0\partial_\mu V-qU,\ q=\frac{q_*\circ\kappa}{\kappa'}>0.
\]
Let $\rho=\kappa^{-1}\circ\kappa_{\rm cf}$ and $T_\mu f=e^{i\mu(\rho-y)}f\circ\rho$. To track the Jacobian, put $K_\mu f=e^{i\mu(\kappa-\id)}f\circ\kappa$ and recall the conformal composition operator $C_\mu$ of \sref{sec:bloch}. Then $T_\mu=C_\mu K_\mu^{-1}$ and $(K_\mu^{-1})^*=M_{\kappa'}K_\mu$. Since $G_{*,\mu}=C_\mu^*D_\mu C_\mu$, the transformed upper right block is $M_{\kappa'}K_\mu G_{*,\mu}K_\mu^{-1}$. Thus
\begin{equation}\label{eq:Rtwo}
 T_\mu^*=T_\mu^{-1}M_{1/\rho'},\ D_\mu+R=T_\mu^*D_\mu T_\mu,\ R=T_\mu^*\partial_\mu[H_\mu,T_\mu].
\end{equation}
Indeed, the $L^2$ adjoint accounts for the Jacobian in the change of variables in the Dirichlet form. In particular $D_\mu+R$ is self-adjoint on $H^1$. The last identity follows from $D_\mu=\partial_\mu H_\mu$, $\partial_\mu T_\mu=M_{\rho'}T_\mu\partial_\mu$ and $T_\mu^*M_{\rho'}T_\mu=I$.

\step{Dependence on the amplitude.}
Only the background varies here. To justify the required differentiations, solve in periodic $H^{20}$ for $p=\kappa_{\rm cf}-\id$ from
\[
 \mathcal F_{\rm cf}(p,\eps)=p-\mathcal H(\eta_*\circ(\id+p))=0.
\]
For $f=\eta_*$, the exponential weight in the proof of Lemma~\ref{le:stokes} ensures normal convergence of $\sum_n\widehat f_n e^{inx}\exp(inp)$ on a small complex ball. Indeed, the $H^{20}$ norm of each summand is at most
$C|\widehat f_n|\langle n\rangle^{20}\exp(C|n|\|p\|_{H^{20}})$, and we can take $C\|p\|_{H^{20}}<\sigma/2$. Hence composition is jointly analytic in $(p,\eps)$ and, on shrinking the ball,
\[
 D_p\mathcal F_{\rm cf}=I-\mathcal H M_{\eta_*'\circ(\id+p)},\ \|(D_p\mathcal F_{\rm cf})^{-1}\|_{H^{20}\to H^{20}}\le2 .
\]
The implicit function theorem gives an analytic $p$ which agrees by local uniqueness with the real coordinate in \sref{sec:bloch}. The periodic primitive $y-\id$ of $c_0/a_*-1$ vanishing at the origin also has a positive strip of analyticity. Applying the same composition estimate to it shows that
$\rho-\id=p+(y-\id)\circ(\id+p)$ is analytic in $\eps$ with values in $H^{20}$.

In particular the first four amplitude derivatives are uniformly bounded in $C^{17,\alpha}$, and $\rho',y'>1/2$ for small real amplitudes. The mixed derivatives needed for the inverse maps follow by differentiation of the inverse identities. For instance, if $\tau=\rho^{-1}$, then
$\partial_\eps\tau=-(\partial_\eps\rho/\rho')\circ\tau$.
Successive differentiation gives uniform bounds up to four amplitude derivatives of $\tau-\id$ in $C^2$ and of $\kappa-\id$ in $C^5$.

\begin{lem}\label{le:cancel}
For all sufficiently small real $\eps$, uniformly in $\mu\in\mathfrak I$,
\begin{equation}\label{eq:jets}
 \begin{aligned}
 &q=1+O_{C^5}(|\eps|^3),\ R=\eps R_1+\eps^2R_2+S,\ \|S\|_{L^2\to H^1}\le C|\eps|^3,\\
 &(R_d)_{jk}=0\ \text{if}\ |\nu_j|+|\nu_k|>d,\ d=1,2 .
\end{aligned}
\end{equation}
The operators $R_1,R_2,S$ are self-adjoint on $L^2$.
\end{lem}
\begin{proof}
The kinematic and Bernoulli conditions give
\[
 B_*=-a_*\eta_*',\ a_*^2(1+(\eta_*')^2)=c^2-2\eta_* .
\]
Taking the positive square root and using the Stokes expansion in \sref{sec:phase}, we obtain
\[
 \begin{aligned}
 &a_*^{-1}=1+\eps\cos x+\eps^2(1/2+\cos 2x)+O(\eps^3),\\
 &B_*'=\eps\cos x+\eps^2\cos2x+O(\eps^3),\ c_0=1-\eps^2/2+O(\eps^3).
\end{aligned}
\]
Since $\kappa'=a_*\circ\kappa/c_0$, the density factor in $U$ gives
\[
 a_*^{-1}-B_*'=1+\eps^2/2+O_{C^5}(\eps^3),\ q=c_0(a_*^{-1}-B_*')\circ\kappa=1+O_{C^5}(\eps^3).
\]
The coefficient of $\eps^2$ in $\eta_*\circ\kappa_{\rm cf}$ is
$\frac12\cos(2x)-\sin^2 x=\cos(2x)-\frac12$. Thus
\[
 \begin{aligned}
 &y(x)=x+\eps\sin x+\tfrac12\eps^2\sin2x+O(\eps^3),\ \kappa_{\rm cf}(x)=x+\eps\sin x+\eps^2\sin2x+O(\eps^3),\\
 &\rho(x)=x+2\eps\sin x+2\eps^2\sin2x+O(\eps^3).
\end{aligned}
\]

\step{The first two coefficients.}
Put $s_j=\operatorname{sgn}\nu_j$, with $\operatorname{sgn}0=0$. First expand $T_\mu$ on each fixed Fourier basis vector. The coefficients $A_1,A_2$ of $\eps,\eps^2$ follow by expanding $e^{i\nu_k(\rho(y)-y)}$,
\[
 (A_1)_{jk}=\nu_k(\delta_{j,k+1}-\delta_{j,k-1}),\ (A_2)_{jk}=-\nu_k^2\delta_{jk} +(\nu_k+\nu_k^2/2)\delta_{j,k+2} +(-\nu_k+\nu_k^2/2)\delta_{j,k-2}.
\]
For $e_j(y)=e^{ijy}$ we have $\partial_\mu e_j=i\nu_j e_j$ and $H_\mu e_j=-i s_j e_j$. The derivative in $\partial_\mu[H_\mu,A_d]$ acts on the output mode. For $d=1,2$,
\[
 W_d(j,k):=(\partial_\mu[H_\mu,A_d])_{jk}
 =i\nu_j(-i)(s_j-s_k)(A_d)_{jk}
 =\nu_j(s_j-s_k)(A_d)_{jk}.
\]
For fixed $j,k$, differentiate the pairing
$\ip{\partial_\mu[H_\mu,T_\mu]e_k}{T_\mu e_j}$ with normalized measure. Both transformed modes are $C^2$ in $\eps$ with values in $H^1$. Thus \eqref{eq:Rtwo} gives
\[
 (R_1)_{jk}=W_1(j,k),\ (R_2)_{jk}=W_2(j,k)+\nu_j\big[W_1(j+1,k)-W_1(j-1,k)\big].
\]
The bracket comes from $A_1^*W_1$. If $W_d(l,k)\ne0$, then $|\nu_l|+|\nu_k|=|l-k|$. Since the total shift at order $d$ is at most $d$, each nonzero contribution satisfies
$|\nu_j|+|\nu_k|\le |j-l|+|l-k|\le d$. No operator-norm expansion of $T_\mu$ is involved.

\step{The operator remainder.}
Set $\mathcal C_\mu=\partial_\mu[H_\mu,T_\mu]$ and $L_{jk}=1+|\nu_j|+|\nu_k|$. We need only the entries with $s_j\ne s_k$. In
\[
 (T_\mu)_{jk}=(2\pi)^{-1}\int_0^{2\pi}e^{i\phi(t)}\,dt,\ \phi(t)=\nu_k\rho(t)-\nu_j t,
\]
$t$ is the independent integration variable. Since $|\nu_j|+|\nu_k|=|j-k|\ge1$ and $\rho'\ge1/2$,
\[
 \phi'(t)=\nu_k\rho'(t)-\nu_j,\ |\phi'(t)|=|\nu_k|\rho'(t)+|\nu_j|\ge L_{jk}/4 .
\]
This includes a zero frequency in either slot. The $C^{17,\alpha}$ bound above gives $\|\phi'/L_{jk}\|_{C^{16}}\le C$. Write $\partial_\eps^r e^{i\phi}=e^{i\phi}b_r$. Then
\[
 b_0=1,\ b_{r+1}=\partial_\eps b_r+i\nu_k(\partial_\eps\rho)b_r .
\]
For $r\le3$ this recursion and the same bounds on the amplitude derivatives of $\rho$ give $\|b_r\|_{C^{16}}\le C\langle\nu_k\rangle^r$.
The operator
$\mathcal A b=-\partial_t(b/(i\phi'))$ satisfies
\[
 \|\mathcal A b\|_{C^{h-1}}\le C L_{jk}^{-1}\|b\|_{C^h},
 \ 1\le h\le16 .
\]
Since the phase increment is $2\pi(k-j)$ and $b_r,\phi'$ are periodic, all boundary terms vanish. Integrating by parts sixteen times yields
\[
 \langle\nu_j\rangle^5 |(\partial_\eps^r\mathcal C_\mu)_{jk}|
 \le C\langle\nu_j\rangle^6\langle\nu_k\rangle^r L_{jk}^{-16}
 \le C L_{jk}^{-7}.
\]
The majorant is square summable in $(j,k)$ uniformly in $\mu$, since $L_{jk}$ is comparable to $1+|j|+|k|$. The finite matrix truncations and their first three derivatives therefore converge uniformly in the Hilbert--Schmidt norm from $L^2$ to $H^5$. This proves $C^3$ dependence in operator norm.

Finally,
$(T_\mu^*g)(x)=e^{i\mu(\tau(x)-x)}\tau'(x)g(\tau(x))$.
For smooth $g$, the chain rule and a change of variables give
\[
 \|\partial_\eps^a T_\mu^* g\|_{H^1}\le C_a\|g\|_{H^{a+1}},
 \ 0\le a\le4.
\]
Integration of the fourth derivative gives a Lipschitz bound for the third derivative in $\mathcal L(H^5,H^1)$. By density and successive integration of the lower derivatives, $T_\mu^*$ is $C^3$ in this operator space. Thus $R=T_\mu^*\mathcal C_\mu$ is $C^3$ from $L^2$ to $H^1$ as a function of $\eps$, with
\[
 \|S\|_{L^2\to H^1}\le\frac{|\eps|^3}{6}
   \sup_{|t|\le|\eps|}\|\partial_t^3 R(t)\|_{L^2\to H^1}.
\]
The supremum is bounded independently of $\mu$. For real $\eps$, \eqref{eq:Rtwo} makes $R$ symmetric on $H^1$. Its bounded extension is self-adjoint on $L^2$, and real difference quotients give the same property for $R_1,R_2$ and hence for $S$.
\end{proof}

\Needspace{10\baselineskip}
\begin{plainremark}
The cubic estimate for $q-1$ in \eqref{eq:jets} is sharp. Indeed,
\[
 \frac1\pi\int_0^{2\pi}\big(q(y)-1\big)\cos y\,dy
    =2\eps^3+O(|\eps|^4).
\]
Write $[\eps^3]$ for the cubic Taylor coefficient and set $\eta_3=[\eps^3]\eta_*$, $c_3=[\eps^3]c$. Lemma~\ref{le:stokes} bounds the remainders by $O(|\eps|^4)$. From $a_*^{-1}=\sqrt{1+(\eta_*')^2}/\sqrt{c^2-2\eta_*}$ and $B_*=-a_*\eta_*'$ we obtain
\[
 {[\eps^3]}\,a_*^{-1}=\eta_3-c_3+\tfrac74\cos x+\tfrac34\cos 3x,\ {[\eps^3]}\,B_*=-\eta_3'-\tfrac14\sin x-\tfrac34\sin 3x .
\]
Thus $[\eps^3](a_*^{-1}-B_*')=\eta_3+\eta_3''-c_3+2\cos x+3\cos 3x$.
Since $\|q'\|_\infty=O(|\eps|^3)$ by \eqref{eq:jets} and $y(x)=x+O(\eps)$,
\[
 q(x)=q(y(x))+O(|\eps|^4)
     =c_0(a_*^{-1}-B_*')(x)+O(|\eps|^4).
\]
The terms through degree two in $a_*^{-1}-B_*'$ are constant, and $c_0=1+O(\eps^2)$. In the first cosine coefficient the unknown $\eta_3$ drops out by integration by parts, since $(1+\partial_x^2)\cos x=0$. This proves the formula and hence $\|q-1\|_{C^5}\asymp|\eps|^3$ in these coordinates. The sharp order here concerns the coefficient $q-1$. A lower bound for spectral growth does not follow.
\end{plainremark}

\subsection{A uniform estimate at high frequencies}

\begin{lem}\label{le:high}
There are $K_{\rm sp},C,\eps_0>0$, independent of $\mu$, such that for $|\eps|<\eps_0$ every fiber eigenvalue with $|\lambda|\ge K_{\rm sp}$ satisfies $|\re\lambda|\le C|\eps|^3$.
\end{lem}
\begin{proof}
Let $\Pi=\mathbf1_{\{|j|\le3\}}$ act on both components. For $|j|\ge4$ we have $|\nu_j|\ge7/2$, so Lemma~\ref{le:cancel} gives $R_d=\Pi R_d\Pi$ for $d=1,2$. Transport, $D_\mu$ and the constant part of $q$ preserve each mode. The only contributions from the high modes to the low modes therefore come from $S$ and $q-1$. On $H^1\times H^1$ and then by bounded extension,
\[
 \|\Pi\mathcal L\Pi\|_{2\to2}\le K_{\rm sp}/2,\ \|\Pi\mathcal L(I-\Pi)\|_{2\to2}\le C|\eps|^3
\]
for a fixed sufficiently large $K_{\rm sp}$. Let $\mathcal L Y=\lambda Y$, $Y=(U,V)$, $\|Y\|_2=1$. For $|\lambda|\ge K_{\rm sp}$ the equation
\[
 (\lambda-\Pi\mathcal L\Pi)\Pi Y=\Pi\mathcal L(I-\Pi)Y
\]
gives $\|\Pi Y\|_2\le C|\eps|^3/|\lambda|$, since $\|(\lambda-\Pi\mathcal L\Pi)^{-1}\|\le 2/|\lambda|$. Consider the real quadratic form
\[
 \mathcal E(Y)=\ip{qU}{U}+\ip{(D_\mu+R)V}{V}.
\]
We need a uniform lower bound only on these eigenvectors. Since $D_\mu\ge7/2$ on the high modes and $\|R\|_{2\to2}=O(|\eps|)$,
\[
 \mathcal E(Y)\ge\tfrac12(1-\|\Pi V\|_2^2)-C|\eps|\ge\tfrac14 .
\]
This also covers the constant direction in the fiber $\mu=0$.

Differentiate the form along the smooth solution $e^{\lambda t}Y$. The two off-diagonal terms cancel by self-adjointness, leaving
\[
 2\re\lambda\,\mathcal E(Y)
 =-c_0\ip{q'U}{U}+c_0\ip{[R,\partial_\mu]V}{V}.
\]
For $V\in H^1$ and $f\in L^2$, self-adjointness of $S$ and skew-adjointness of $\partial_\mu$ give
\[
 \ip{S\partial_\mu V}{f}=-\ip{V}{\partial_\mu S f},\ \|[S,\partial_\mu]\|_{2\to2}\le 2\|\partial_\mu S\|_{2\to2}\le C|\eps|^3 .
\]
Here $Sf\in H^1$ by \eqref{eq:jets}. Put $R_{\rm low}=\eps R_1+\eps^2R_2$. Since $\partial_\mu$ commutes with $\Pi$ and is bounded on its range uniformly in $\mu$,
\[
 \big|\ip{[R_{\rm low},\partial_\mu]V}{V}\big|
 \le C|\eps|\|\Pi V\|_2^2\le C|\eps|^7/|\lambda|^2 .
\]
Using $\|q'\|_\infty\le C|\eps|^3$ and $\mathcal E(Y)\ge1/4$ in the energy identity proves the claim.
\end{proof}

\subsection{Double eigenvalues in a bounded spectral window}

Set $V=i\wt V$ and multiply the resulting generator by $-i$. The resulting spectral parameter is $\omega=-i\lambda$. The new operator $M_\eps$ has diagonal entries $c_0\nu_j$, upper right block $D_\mu+R$ and lower left block $q$. Its Fourier matrix is real. Indeed $q$ is even and $\rho$ is odd, so $T_\mu$ has real entries, and \eqref{eq:Rtwo} applies. Conjugation of Fourier coefficients at fixed $\mu$ here differs from physical conjugation, which pairs opposite fibers.

At zero amplitude the frequencies are $\nu\pm\sqrt{|\nu|}$. Let $k<l$ denote two actual frequencies in $\mu+\mathbb Z$, and put $p=l-k$. For equal signs of the square roots, a collision would require
$p=|\sqrt{|l|}-\sqrt{|k|}|\le\sqrt p$. Equality forces $p=1$ with one endpoint zero, and the common eigenvalue is zero. For opposite signs, $p=\sqrt{|k|}+\sqrt{|l|}$. If $k<0<l$, then $p<p^2\le2p$, so $p=2$ and $(k,l)=(-1,1)$, again giving zero. If $0\le k<l$, then $\sqrt l-\sqrt k=1$, whence
\[
 k=(p-1)^2/4,\ l=(p+1)^2/4,\ \omega=(p^2-1)/4 .
\]
For $p\ge2$ the positive values of $\omega$ increase strictly with $p$, so a third frequency cannot participate. The positive collisions are
\[
\begin{array}{c|c|c|c}
 p & \mu &(k,l)&\omega\\ \hline
 2&1/4&(1/4,9/4)&3/4\\
 2h+1,\ h\ge1&0&(h^2,(h+1)^2)&h(h+1)\\
 2h,\ h\ge2&1/4&((h-1/2)^2,(h+1/2)^2)&h^2-1/4 .
\end{array}
\]
Reflection sends $(\mu,k,l,\omega)$ to $(-\mu,-l,-k,-\omega)$. Thus the negative collisions for even $p$ occur at $\mu=-1/4$ modulo integers. The two branches of a single mode coincide only at $\nu=0$. At $\mu=0$ this mode contributes a Jordan block of size two at zero, and $k=\pm1$ each contribute one additional zero eigenvalue.

\Needspace{6\baselineskip}
\begin{proof}[Proof of Theorem~\ref{ma:peak}]
By Lemma~\ref{le:high} it suffices to study $|\omega|\le K_{\rm sp}$, where $\omega=-i\lambda$. A simple real eigenvalue remains real since a small conjugation-invariant disk around it contains just one eigenvalue counted with multiplicity. At $(\mu,\eps)=(0,0)$ all nonzero frequencies $\omega$ satisfy $|\omega|\ge 2-\sqrt2$. Hence $|\lambda|=1/4$ isolates the four-dimensional zero cluster, which persists by resolvent continuity and is covered by \cite[Theorem~2.3]{BMV}.

At a nonzero double eigenvalue choose a positively oriented isolating circle $\Gamma$ symmetric about the real axis. For $\mu$ near the collision and $\eps$ small let $J_0=J_0(\mu)$ and $J_\eps=J_\eps(\mu)$ be the Riesz projections for $M_0$ and $M_\eps$ on this circle. On $\mathcal V_0=\operatorname{ran}J_0$ define
\[
 \mathsf D_\eps=J_0J_\eps|_{\mathcal V_0},\ \mathsf N_\eps=J_0M_\eps J_\eps|_{\mathcal V_0}.
\]
The resolvent expansion below gives $J_\eps-J_0=O(\eps)$ uniformly on a small closed neighborhood of the collision parameter. Thus $\mathsf D_\eps=I+O(\eps)$ has a uniformly bounded inverse. The map $J_\eps|_{\mathcal V_0}$ is injective and both ranges have dimension two, so it identifies $\mathcal V_0$ with $\operatorname{ran}J_\eps$. Its inverse on the latter space is $\mathsf D_\eps^{-1}J_0$. In these coordinates the restriction of $M_\eps$ is
\[
 \mathsf H_\eps=\mathsf D_\eps^{-1}\mathsf N_\eps .
\]
Use the flat eigenvectors $(1,\pm1/\sqrt{|\nu|})$ on the two modes, in order of increasing $|\nu|$. Both frequencies stay away from zero, even at collisions with $\mu=0$, so this basis is locally uniformly well conditioned. At collision the larger absolute frequency is at least $9/4$, including for $p=2$, and it remains above $2$ nearby.

By \eqref{eq:jets},
\[
 M_\eps=M_0+\eps B_1+\eps^2 B_2+O_{H^1\to L^2}(\eps^3).
\]
Here $B_1$ has only the upper right block $R_1$. The operator $B_2$ has the upper right block $R_2$ and a diagonal transport correction, since $c_0=1-\eps^2/2+O(\eps^3)$ and $q-1=O_{C^5}(\eps^3)$. The flat inverse $R_0=(\zeta-M_0)^{-1}$ preserves each Fourier mode and is uniformly bounded from $L^2$ to $H^1$ on $\Gamma$ for $\mu$ in a small closed neighborhood. Set $\mathsf{B}=(M_\eps-M_0)R_0$ on this contour. For small $\eps$, $\|\mathsf{B}\|_{2\to2}\le C\eps\le1/2$ and
\[
 (\zeta-M_\eps)^{-1}=R_0\big(I+\mathsf{B}+\mathsf{B}^2+\mathsf{B}^3(I-\mathsf{B})^{-1}\big).
\]
Thus the coefficients at orders one and two are
\[
 R_0 B_1 R_0,\ R_0 B_2 R_0+R_0 B_1 R_0 B_1 R_0 ,
\]
with remainder $O_{L^2\to H^1}(\eps^3)$. By \eqref{eq:jets} the entire row and column of $R_1,R_2$ at the higher mode vanish. Let $\Pi_h$ project onto both components of this mode. The transport correction in $B_2$ need not vanish there, but preserves the mode. Consequently
\[
 [\Pi_h,B_1]=[\Pi_h,B_2]=[\Pi_h,R_0]=[\Pi_h,J_0]=0 .
\]
In particular, the term with two factors of $B_1$ also commutes with $\Pi_h$. Put $R_\eps(\zeta)=(\zeta-M_\eps)^{-1}$. Uniformly on $\Gamma$ we have $[\Pi_h,R_\eps(\zeta)]=O(\eps^3)$. The contour identities
\[
 J_\eps=\frac{1}{2\pi i}\int_\Gamma R_\eps(\zeta)\,d\zeta,\ M_\eps J_\eps=\frac{1}{2\pi i}\int_\Gamma \zeta R_\eps(\zeta)\,d\zeta
\]
give the same commutator bound for both operators. Since $\Pi_h$ commutes with $J_0$, its restriction $P_h=\Pi_h|_{\mathcal V_0}$ satisfies
\[
 [P_h,\mathsf D_\eps]=O(\eps^3),\ [P_h,\mathsf N_\eps]=O(\eps^3).
\]
The second contour integral also bounds $\mathsf N_\eps$ uniformly. Commuting $P_h$ through $\mathsf D_\eps\mathsf H_\eps=\mathsf N_\eps$ therefore yields
\[
 [P_h,\mathsf H_\eps]=\mathsf D_\eps^{-1}
 \big([P_h,\mathsf N_\eps]-[P_h,\mathsf D_\eps]\mathsf H_\eps\big)
 =O(\eps^3).
\]
Conjugation of Fourier coefficients at fixed $\mu$ preserves both contour integrals because the Fourier matrix is real and $\Gamma$ is symmetric. In the ordered real basis above,
\[
 P_h=\begin{pmatrix}0&0\\0&1\end{pmatrix},\ \mathsf H_\eps=\begin{pmatrix}a&b\\c&d\end{pmatrix},\ [P_h,\mathsf H_\eps]=\begin{pmatrix}0&-b\\c&0\end{pmatrix},
 \ a,b,c,d\in\R .
\]
Thus $|b|+|c|=O(\eps^3)$ uniformly in this neighborhood. For either eigenvalue the discriminant gives
\[
 |\im\omega|^2=\max\{0,-(a-d)^2/4-bc\}\le |bc|=O(\eps^6).
\]

For completeness, the required continuity in $\mu$ holds across zero. At fixed amplitude the phase in $T_\mu$ gives local Lipschitz dependence of $T_\mu$ on $H^1$ and of $T_\mu^*$ on $L^2$. Since $\|D_\mu-D_{\mu'}\|_{2\to2}\le|\mu-\mu'|$, \eqref{eq:Rtwo} gives continuity of the transformed operator from $H^1$ to $L^2$. For the amplitude perturbation we use \eqref{eq:jets}. At the seam of the Floquet circle the modes are relabeled by an integer shift.

We specify how the uniform constants are chosen. For each point of the product of the Floquet circle with the closed disk $|\omega|\le K_{\rm sp}$, use a product neighborhood of one of the following types. At a flat resolvent point the inverse stays bounded by continuity and a Neumann series. At a simple or double root use the interior of the corresponding isolating circle and its parameter neighborhood. At the origin use the four-root cluster. This is an open cover relative to the product. A finite subcover gives a positive minimum of the allowed amplitude bounds and a finite maximum of the local cubic constants. In particular we never take a supremum of estimates over infinitely many double roots.

Choose $\mu_0>0$ strictly inside the parameter interval for the zero cluster. Decrease the common amplitude bound until $\underline\mu(\eps)<\mu_0$. In the remainder of this interval with $|\mu|\ge\mu_0$ all four eigenvalues of the original generator are imaginary by \sref{sec:bloch}. The finite cover and Lemma~\ref{le:high} now give the asserted bound on the entire complement, including $|\lambda|=K_{\rm sp}$.

Finally, with $x=\mu/\eps$, \eqref{eq:bfg} gives uniformly on the positive open band
\[
 \eps^{-4}g_\eps(\mu)^2=x^2(8-x^2)/64+O(\eps).
\]
The leading term has maximum $1/4$ at $x=2$, and $2\eps$ belongs to the band. Together with the cubic bound this gives $\omega_*=\eps^2/2+O(\eps^3)$.
\end{proof}

\Needspace{9\baselineskip}
\subsection{Dimension and linearization at the chosen threshold}\label{sec:dimension}

\Needspace{6\baselineskip}
\begin{proof}[Proof of Theorem~\ref{ma:answer}]
By \sref{sec:bloch} and Theorem~\ref{ma:peak}, $C\eps^3<\theta_\eps<g_\eps(1/N_\eps)\le\omega_*<2\theta_\eps$. Only the simple growing branch of the principal band and its reflection can contribute, and $d_0=1$ in \eqref{eq:parametrization}. Theorem~\ref{ma:all} and Proposition~\ref{pr:Z} give the analytic manifolds and the conjugacy to linear dynamics. On the chosen torus, $2/N_\eps=4\eps+O(\eps^2)$ already lies outside the open band. Hence only $\pm1/N_\eps$ contribute. The conjugate lines give real dimension two.

On the line the selected set contains $[\eps,2\eps]$ by \sref{sec:bloch}, giving infinite real dimension. For $0<\mu<1/2$ the multiplier $D_\mu$ is affine in $\mu$, and $C_\mu$ and its inverse depend analytically on $\mu$. Thus $L_\mu$ is analytic from $H^1$ to $L^2$, and the rank-one Riesz projection gives an analytic eigenvalue on the open band. Its real part is nonconstant by the distinct leading terms at $\mu=\eps,2\eps$. The level set at $\theta_\eps$ therefore has measure zero. Since $A$ acts by a scalar on each selected fiber, dominated convergence yields
\[
 e^{2\theta_\eps\tau}\|e^{-\tau A}z\|_{X^0}^2
 =\int_{\{g_\eps(|\mu|)\ge\theta_\eps\}}
   e^{-2(g_\eps(|\mu|)-\theta_\eps)\tau}\|z_\mu\|_{X^0_\mu}^2\,d\mu
 \longrightarrow0 .
\]
The limit is for fixed $z$. On the torus the analogous sum has two terms, both with growth strictly above $\theta_\eps$. In the parameterization $K$ of Proposition~\ref{pr:Z}, $d_0=1$ gives $w(-\tau)=K(e^{-\tau A}z)$. Local Lipschitz continuity into $X^s$ and $K(0)=0$ now give
\[
 e^{\theta_\eps\tau}\|w(-\tau)\|_{X^s}
 \le C e^{\theta_\eps\tau}\|e^{-\tau A}z\|_{X^0}\longrightarrow0 .
\]
The wave packets in \sref{sec:sharp} show why the limit on the line cannot be uniform on a parameter ball. The converse follows from Theorem~\ref{ma:all}, and reversibility gives the stable side.
\end{proof}

\subsection{Sharpness of the rate condition and nonlinear instability}\label{sec:sharp}

At $\theta_\eps$ in Theorem~\ref{ma:answer}, condition \eqref{eq:rate}, critical big-$O$ decay and critical little-$o$ decay define the same local set. On the line the last assertion holds trajectory by trajectory. Indeed, $g_\eps$ crosses the threshold continuously. For each large $n$ choose a real unit wave packet $z_n$ supported on the positive-measure set $0<g_\eps-\theta_\eps<1/n$ and its reflection. Then
\[
 e^{n\theta_\eps}\|e^{-nA}z_n\|_{X^0}\ge e^{-1}.
\]
Since $PK$ is locally invertible with Lipschitz inverse, for any sufficiently small fixed $\delta>0$ we have
$e^{n\theta_\eps}\|K(\delta e^{-nA}z_n)\|_{X^s}\ge c\delta e^{-1}$.
Thus convergence fails to be uniform even on a small parameter ball.

On the line, no single rate below $\theta_\eps$ selects this graph. Indeed, fix $0<r<\theta_\eps$ and choose $r<\theta_1<\theta_2=\theta_\eps$. Write $E_i,P_i,K_{g,i}$ for the spaces, projections and graphs at these thresholds. By \eqref{eq:bfg}, $g_\eps$ rises continuously from zero to a value above $\theta_2$. Hence $\theta_1<g_\eps<\theta_2$ on a nonempty open set, so $E_1\supsetneq E_2\ne0$. For a real unit vector $v\in E_1\cap E_2^\perp$ take $w_0=K_{g,1}(\delta v)$. Its past orbit decays at rate $r$, while $P_2w_0=O(\delta^2)$ in $X^0$ and $\|w_0\|_{X^s}\gtrsim|\delta|$. Membership in the second graph would give $w_0=K_{g,2}(P_2w_0)=O_{X^s}(\delta^2)$, impossible for small nonzero $\delta$.

Fix a small nonzero $z_0\in E_{\theta_\eps}$ and start the orbit through $U_*+K_g(z_0)$ at time $-T$. By Proposition~\ref{pr:orbit} the initial perturbation tends to zero as $T\to\infty$, yet after time $T$ its norm is at least $\|PK_g(z_0)\|_{X^0}=\|z_0\|_{X^0}$. On the line this proves instability of the prescribed equilibrium under localized perturbations.

On $\mathbb T_{N_\eps}$ there is a stronger conclusion. Let $\mathcal P_{2\pi}$ consist of all $2\pi$-periodic states in $X^s$. Since $E_{\theta_\eps}$ is supported on the two nonzero fibers $\pm1/N_\eps$, we have $P(U_*-\widetilde U)=0$ for every $\widetilde U\in\mathcal P_{2\pi}$. Hence
\[
 \inf_{\widetilde U\in\mathcal P_{2\pi}}
 \|U_*+K_g(z_0)-\widetilde U\|_{X^s}
 \ge \|PK_g(z_0)\|_{X^0}=\|z_0\|_{X^0}>0 .
\]
This includes the Stokes family with varying phase and amplitude. The bound concerns the pair of surface variables at fixed $\eps$ and period. Chen and Su \cite[Theorem~1.1]{ChenSu} give a quantitative instability estimate for the wave profile.

Proposition~\ref{pr:log} leaves open convergence with zero logarithmic rate. We make no claim of uniform chart sizes as $N\to\infty$ or $\eps\to0^+$, or of homoclinic return.

\appendix

\section{A short-time obstruction in equal-order Sobolev spaces}\label{sec:bad}

\begin{prop}\label{pr:bad}
At the small nonzero backgrounds considered here, the realization of $L$ on $X^s$ with domain $X^{s+1}$ cannot generate a strongly continuous semigroup. This holds on the line and on each fixed torus.
\end{prop}
\begin{proof}
Suppose such a semigroup exists, complexifying if necessary. The fixed shear and transport transformation of \sref{sec:density} are isomorphisms at each of the two Sobolev orders. Without removing the quasiperiodic factor the transformed equations read
\[
 U_t=c_0U_y+(D+R)V,\ V_t=c_0V_y-q(y)U ,
\]
where the $L^2$ bound for $R$ follows from \eqref{eq:jets} by direct integration over the fibers, or by a finite direct sum on the torus. For smooth initial data the semigroup solution is continuous into $X^{s+1}$ by graph norm equivalence and differentiable into $X^s$. It is therefore the unique classical solution in the mixed space of Lemma~\ref{le:group}, transported to $L^2\times H^{1/2}$.

Choose a nonzero smooth function $\chi$ on $M$, with compact support if $M=\R$. For positive integers $n$ set $x=y+c_0t$, $\sigma=\sqrt n\,t$ and define
\[
 U^{a}=\sqrt n\,e^{inx}u(\sigma,x),\ u=\chi(x)\frac{\sin(\sqrt{q(x)}\,\sigma)}{\sqrt{q(x)}},\ V^{a}=e^{inx}v(\sigma,x),\ v=\chi(x)\cos(\sqrt{q(x)}\,\sigma).
\]
Choose a fixed small $\sigma_0>0$ with $\|u(\sigma_0)\|_2>0$. For $0\le\sigma\le\sigma_0$ the first residual is $ne^{inx}v-(D+R)e^{inx}v$. Since $\big||n+\xi|-n\big|\le|\xi|$, its $L^2$ norm is bounded by $\|\dd_x v\|_2+\|R\|_{2\to2}\|v\|_2=O(1)$. The second residual is
\[
 \sqrt n\,e^{inx}\big(q(x-c_0t)-q(x)\big)u .
\]
After removal of the carrier its $H^1$ norm is $O(\sqrt n\,t)=O(1)$, so its $H^{1/2}$ norm including the carrier is $O(\sqrt n)$. The mixed group is bounded on compact time intervals. Duhamel's formula therefore gives an $O(1)$ mixed-norm error at $t_n=\sigma_0/\sqrt n$ for the exact solution with the same initial data.

Project onto the frequency band $[n/2,3n/2]$. Translation preserves its Fourier mass, and the shifted fixed envelope has asymptotically all its mass in this band. Thus the first component of the exact solution has band $L^2$ norm at least $c\sqrt n$ for large $n$. It follows that
\[
 \|(U,V)(t_n)\|_{X^s}\ge c n^{s+1/2},\ \|(U,V)(0)\|_{X^s}\le Cn^s .
\]
This contradicts local uniform boundedness of the assumed semigroup.
\end{proof}

\Needspace{7\baselineskip}
\section*{DATA AVAILABILITY STATEMENT}
The data and computational materials that support the findings of this study are available from the corresponding author upon reasonable request.

\phantomsection

\addcontentsline{toc}{section}{References}

\begin{thebibliography}{99}
\small
\setlength{\itemsep}{1pt}\setlength{\parsep}{0pt}
\bibitem{Berti}
M. Berti.
Long time dynamics of space periodic water waves.
In \emph{Proceedings of the International Congress of Mathematicians 2026}, Vol.~5,
SIAM, 2026, 213--233. \doi{10.1137/25M1802547}. \arX{2512.22115}.

\bibitem{BCMV}
M. Berti, L. Corsi, A. Maspero and P. Ventura.
Infinitely many isolas of modulational instability for Stokes waves.
Preprint (2024). \arX{2405.05854}.

\bibitem{BCMVlim}
M. Berti, L. Corsi, A. Maspero and P. Ventura.
On higher order isolas of unstable Stokes waves.
\emph{Boll. Unione Mat. Ital.} \textbf{19} (2026), 493--512.
\doi{10.1007/s40574-025-00500-8}.

\bibitem{DNO}
M. Berti, A. Maspero and P. Ventura.
On the analyticity of the Dirichlet--Neumann operator and Stokes waves.
\emph{Atti Accad. Naz. Lincei Cl. Sci. Fis. Mat. Natur.}
\textbf{33} (2022), 611--650. \doi{10.4171/RLM/983}. \arX{2201.04675}.

\bibitem{BMV}
M. Berti, A. Maspero and P. Ventura.
Full description of Benjamin--Feir instability of Stokes waves in deep water.
\emph{Invent. Math.} \textbf{230} (2022), 651--711.
\doi{10.1007/s00222-022-01130-z}. \arX{2109.11852}.

\bibitem{Isola}
M. Berti, A. Maspero and P. Ventura.
First isola of modulational instability of Stokes waves in deep water.
\emph{EMS Surv. Math. Sci.} \textbf{12} (2025), 79--122. \doi{10.4171/EMSS/91}.

\bibitem{CFL}
X. Cabr\'e, E. Fontich and R. de la Llave.
The parameterization method for invariant manifolds I. Manifolds associated to non-resonant subspaces.
\emph{Indiana Univ. Math. J.} \textbf{52} (2003), 283--328.
\doi{10.1512/iumj.2003.52.2245}.

\bibitem{ChenSu}
G. Chen and Q. Su.
Nonlinear modulational instabililty of the Stokes waves in 2D full water waves.
\emph{Comm. Math. Phys.} \textbf{402} (2023), 1345--1452.
\doi{10.1007/s00220-023-04747-0}.

\bibitem{CraigSulem}
W. Craig and C. Sulem.
Numerical simulation of gravity waves.
\emph{J. Comput. Phys.} \textbf{108} (1993), 73--83.
\doi{10.1006/jcph.1993.1164}.

\bibitem{CD}
R. P. Creedon and B. Deconinck.
A high-order asymptotic analysis of the Benjamin--Feir instability spectrum in arbitrary depth.
\emph{J. Fluid Mech.} \textbf{956} (2023), A29.
\doi{10.1017/jfm.2022.1031}.

\bibitem{EN}
K.-J. Engel and R. Nagel.
\emph{One-Parameter Semigroups for Linear Evolution Equations}.
Graduate Texts in Mathematics 194, Springer, 2000. \doi{10.1007/b97696}.

\bibitem{IWZ}
M. Ifrim, J. Wilkening and X. Zhao.
Local well-posedness of spatially quasiperiodic gravity water waves in two dimensions.
\emph{Adv. Math.} \textbf{501} (2026), 111095.
\doi{10.1016/j.aim.2026.111095}.

\bibitem{Kato}
T. Kato.
\emph{Perturbation Theory for Linear Operators}.
Classics in Mathematics, Springer, 1995. \doi{10.1007/978-3-642-66282-9}.

\bibitem{LZ}
Z. Lin and C. Zeng.
Unstable manifolds of Euler equations.
\emph{Comm. Pure Appl. Math.} \textbf{66} (2013), 1803--1836.
\doi{10.1002/cpa.21457}. Corrigendum, \textbf{67} (2014), 1215--1217.
\doi{10.1002/cpa.21521}.

\bibitem{LWZ}
Z. Lin, Y. Wang and C. Zeng.
Unstable manifolds of stratified Euler equations.
Preprint (2026). \arX{2608.05370}.

\bibitem{NS}
H. Q. Nguyen and W. A. Strauss.
Proof of modulational instability of Stokes waves in deep water.
\emph{Comm. Pure Appl. Math.} \textbf{76} (2023), 1035--1084.
\doi{10.1002/cpa.22073}.

\bibitem{SY}
C. Shao and H. Yang.
Local invariant structures in the dynamics of capillary water jet.
Preprint (2026). \arX{2602.23064}.

\bibitem{SZ}
J. Shatah and C. Zeng.
Invariant manifolds for capillary waves and a class of quasilinear PDEs.
Preprint (2026). \arX{2602.17844}.

\bibitem{Zakharov}
V. E. Zakharov.
Stability of periodic waves of finite amplitude on the surface of a deep fluid.
\emph{J. Appl. Mech. Tech. Phys.} \textbf{9} (1968), 190--194. \doi{10.1007/BF00913182}.
\end{thebibliography}
\end{document}